\documentclass[11pt,a4paper,reqno]{amsart}
\usepackage[T1]{fontenc}
\usepackage[utf8]{inputenc}
\usepackage{lmodern}
\usepackage{amsmath,amssymb,amsthm,mathtools}
\usepackage{enumitem}
\usepackage[a4paper,margin=25mm]{geometry}
\usepackage{xcolor}
\usepackage[
colorlinks=true,
linkcolor=blue,
citecolor=blue,
urlcolor=blue,
pdftitle={Sums of two powers of invertible matrices over finite fields},
pdfauthor={Yihong Yang, Xiwang Cao, Gaojun Luo},
pdfsubject={Finite fields, matrix powers, additive decompositions}
]{hyperref}

\newtheorem{theorem}{Theorem}[section]
\newtheorem{lemma}[theorem]{Lemma}
\numberwithin{equation}{section}
\DeclareMathOperator{\tr}{tr}
\DeclareMathOperator{\Tr}{Tr}
\DeclareMathOperator{\GL}{GL}

\newcommand{\F}{\mathbb F}
\begin{document}
	\title{Matrices as Sums of two $k$-th powers of invertible matrices over finite fields}
		\author[G. Luo]{Gaojun Luo\textsuperscript{1,2,*}}
	\author[Y. Yang]{Yihong Yang\textsuperscript{1}}
	\author[X. Cao]{Xiwang Cao\textsuperscript{1,2}}
	
	\thanks{\textsuperscript{1}
		School of Mathematics,
		Nanjing University of Aeronautics and Astronautics,
		Nanjing 211106, China.}
	
	\thanks{\textsuperscript{2}
		Key Laboratory of Mathematical Modelling
		and High Performance Computing of Air Vehicles (MIIT),
		Nanjing 211106, China.}
	
	\thanks{\textsuperscript{*}Corresponding author.}
	
	\thanks{E-mail addresses:
		gaojun\_luo@nuaa.edu.cn (G. Luo), yangyihong@nuaa.edu.cn (Y.Yang),		xwcao@nuaa.edu.cn (X. Cao).}
	
	\begin{abstract}
		Let $\F_q$ be the field of $q$ elements and let $n,k$ be positive integers.
		We prove that every nonzero $n\times n$ matrix over $\F_q$ is a sum
		of two $k$-th powers of invertible matrices whenever $k\ge5$ and
		$
		q^n>(k-1)^2(k-2)^2+3k-1.
		$
		For $k=1,2,3,4$, it suffices that $q^n>2,5,16,41$, respectively.
		These bounds hold in every characteristic.  
		Under the same conditions, if $n\ge3$, every nonscalar matrix
		$\mathbf A$ over $\F_q$ admits at least
		$(q-1)d_1d_{n-1}d_nq^{(n-1)^2}$ ordered representations, where $d_r=\gcd(k,q^r-1)$ for each $r\ge1$.
		This bound is attained by a nonscalar matrix when $q=k=2$ and $n=3$.
		The counting argument uses 
		additive character sums over finite extensions of $\F_q$.
	\end{abstract}
	\maketitle
	
	\section{Introduction}\label{sec:introduction}
	
	Let $\F_q$ be the field of $q$ elements, of characteristic $p$ and
	let $n,k$ be positive integers. Write $\operatorname{M}_n(\F_q)$ for
	the algebra of $n\times n$ matrices over $\F_q$ and $\GL_n(\F_q)$ for
	its group of invertible matrices. We ask which matrices $\mathbf A$
	are sums of two $k$-th powers of invertible matrices and how many such
	representations each $\mathbf A$ admits. Writing $\#S$ for the
	cardinality of a finite set $S$, we count ordered pairs by
	\begin{equation}\label{eq:N-definition}
		N_k(\mathbf A)=
		\#\{(\mathbf X,\mathbf Y)\in\GL_n(\F_q)^2:
		\mathbf X^k+\mathbf Y^k=\mathbf A\}.
	\end{equation}
	We write $\tr\mathbf A$ for
	its trace and call it scalar if $\mathbf A=a\mathbf I$ for some
	$a\in\F_q$, where $\mathbf I$ is the identity matrix.
	
	In dimension one the question is whether $a=x^k+y^k$ has a solution
	with $x,y\in\F_q^\times$, the set of nonzero elements of $\F_q$.
	Weil in~\cite{weil} used character sums to count solutions of diagonal
	equations over finite fields. For the equation with $x,y\in\F_q$,
	Small in~\cite{small} proved that $q>(k-1)^4$ suffices to represent
	every $a\in\F_q$. Winterhof and van de Woestijne in~\cite{winterhof}
	determined the minimum number of summands needed to represent every
	field element for two infinite families of exponents and field sizes.
	Lidl and Niederreiter in~\cite{ref8}
	give estimates for diagonal equations over finite fields.
	Conrad in~\cite{conrad} explains the relation between Gauss and
	Jacobi sums. To count solutions with both coordinates nonzero,
	we also use the Hasse--Weil--Serre bound as stated by Stichtenoth
	in~\cite{stichtenoth}.

	For matrices, even the first two exponents illustrate the role of the
	roots. Zelinsky in~\cite{zelinsky} proved that every linear map on a
	finite-dimensional vector space is a sum of two invertible maps,
	with the sole exception of the identity in dimension one over $\F_2$.
	For $k=2$, Griffin and Krusemeyer in~\cite{griffin} proved that over a
	field of characteristic two a matrix is a sum of two squares precisely
	when its trace is a square in the field. For matrices of size at least
	two over a commutative ring $R$ with identity, Vaserstein
	in~\cite{vaserstein} characterized sums of squares by the condition
	that the trace be a square modulo $2R$.
	Over finite fields, You in~\cite{you} studied sums $\mathbf X^2+\mathbf Y^2$
	with both $\mathbf X$ and $\mathbf Y$ invertible.
	For $q>2$ and even $n$, his theorem gives $N_2(\mathbf A)>0$ for
	every $\mathbf A$, as recorded by Kishore, Vasiu and Zhan
	in~\cite{ref6}.
	
	A related Waring problem asks how many values of a noncommutative
	polynomial on matrices suffice to represent a given matrix. Bre\v{s}ar in~\cite{bresar} obtained bounds on the number
	of polynomial values needed to express matrix commutators as signed
	sums in characteristic zero. For a noncommutative polynomial $f$
	whose values on complex $n\times n$ matrices are not all scalar,
	Bre\v{s}ar and \v{S}emrl in~\cite{bresar-semrl} expressed every
	trace-zero matrix as the sum of two differences of values of $f$.
For $n\ge2$, Bre\v{s}ar and \v{S}emrl~\cite{citekey}
proved that, over an algebraically closed field of characteristic zero,
every trace-zero $n\times n$ matrix is a linear combination of three
matrix values of any nonconstant noncommutative polynomial of degree
at most $n+1$.
	Over an algebraically closed field of characteristic zero,
	Bre\v{s}ar and Vol\v{c}i\v{c} in~\cite{bresar-volcic} obtained a
	single difference for a fixed nonconstant rational function once the
	matrix size is sufficiently large.
	
	Over finite fields, bounds for a general exponent $k$ depend on how
	the field size and the matrix size are allowed to vary.
	Demiro\u{g}lu Karabulut in~\cite{karabulut} obtained two-power
	representations in matrix rings for several odd exponents outside
	explicit exceptional characteristics. For fixed $k$ and sufficiently
	large $q$, Kishore in~\cite{kishore} proved that two summands suffice
	in dimensions one and two and that three suffice in higher dimensions.
	Kishore and Singh in~\cite{kishore-singh} obtained two summands in
	every dimension for $q$ sufficiently large in terms of $k$ alone.
	Kishore, Vasiu and Zhan in~\cite{ref6} gave the explicit sufficient
	condition $q\ge(k-1)^4+6k$ and also studied representations with
	invertible or diagonalizable roots. Allowing the dimension to vary
	gives a different size condition. Breaz in~\cite{ref1}
	proved that $q>2$ and $q^n>(k-1)^4$ suffice for two powers with roots
	in $\operatorname{M}_n(\F_q)$ and noted that the scalar equation
	admits a sharper estimate. Kishore and Mallick in~\cite{ref5}
	proved the same unrestricted two-power conclusion whenever the
	cardinality $q^{n^2}$ of the matrix algebra is sufficiently large
	in terms of $k$, including $q=2$.
	
	Our first theorem gives an explicit condition on $q^n$ under which
	both roots can be chosen in $\GL_n(\F_q)$. 
	\begin{theorem}\label{thm:existence}
		Let $q$ be a prime power and let $n,k$ be positive integers. If
		\begin{equation}\label{eq:threshold}
			q^n>
			\begin{cases}
				2,&k=1,\\
				5,&k=2,\\
				16,&k=3,\\
				41,&k=4,\\
				(k-1)^2(k-2)^2+3k-1,&k\ge5,
			\end{cases}
		\end{equation}
		then every nonzero $\mathbf A\in\operatorname{M}_n(\F_q)$ is a sum of
		two $k$-th powers of invertible matrices.
	\end{theorem}
	
	For every $k\ge4$, the threshold for $q^n$ in~\eqref{eq:threshold}
	is strictly smaller than  the threshold in
	\cite{ref1}. Thus, for fixed $q$ and $n$, our
	condition can admit larger exponents. Our second theorem gives a lower bound of $N_k(\mathbf A)$.

	\begin{theorem}\label{thm:counting}
		Let $q$ be a prime power and let $n,k$ be positive integers. Let $
		d_r=\gcd(k,q^r-1) $ for $r\ge1$.  Let $\mathbf A\in\operatorname{M}_n(\F_q)$ be nonzero.
		Let $	N_k(\mathbf A)$ be defined by \eqref{eq:N-definition}. If~\eqref{eq:threshold} holds, then
		\begin{equation}\label{eq:threshold-count}
			N_k(\mathbf A)\ge
			\begin{cases}
				d_n^2, & \mathbf A\text{ scalar},\\
				\max\{d_1^2,q-1\}, & \mathbf A\text{ nonscalar},\ n=2,\\
				(q-1)d_1d_{n-1}d_nq^{(n-1)^2},
				& \mathbf A\text{ nonscalar},\ n\ge3.
			\end{cases}
		\end{equation}
	\end{theorem}
	
Theorem~\ref{thm:counting} gives a quantitative form of
Theorem~\ref{thm:existence}.
For $n\ge3$, the lower bound in Theorem~\ref{thm:counting} is uniform over all nonscalar
matrices and applies also when $q=2$.
The bound is attained by a nonscalar matrix when $q=k=2$ and $n=3$.
Kishore and Mallick in~\cite{ref4} estimated the number of
additive decompositions for certain prescribed pairs of
conjugacy classes.
Here we combine counts over suitable pairs of classes with
the numbers of invertible $k$-th roots of their elements
to obtain explicit lower bounds for $N_k(\mathbf A)$.

The proofs use character-sum estimates over finite extensions
of $\F_q$ to select these classes.
Carlitz in~\cite{carlitz} counted monic irreducible polynomials
of prescribed degree and trace. Yucas in~\cite{yucas}
obtained an integer recurrence for the count with nonzero trace.
The connection with invertible matrix roots follows from the
fact that multiplication by $u^k$ is the $k$-th power of
multiplication by $u$ when $u\ne0$.
For Theorem~\ref{thm:existence}, the resulting polynomials are
combined with the  theorem of Kishore and Mallick
in~\cite{ref5}.
For Theorem~\ref{thm:counting}, we sum over suitable squarefree
characteristic polynomials, at least one of which has a root
in $\F_q$, weighting each decomposition by the product of
the numbers of invertible $k$-th roots of its summands.
	
In terms of organization, after this introduction comes the preliminaries in Section \ref{sec:preliminaries}. Section~\ref{sec:existence}
	proves Theorem~\ref{thm:existence}, including the direct constructions
	over $\F_2$ in dimensions three and four.
	Section~\ref{sec:counting} proves Theorem~\ref{thm:counting}. Section \ref{sec:conclusion} concludes this paper.
	
	\section{Preliminaries}\label{sec:preliminaries}
	
	Throughout this paper, $q$ is a prime power of characteristic $p$ and $n,k$ are
	positive integers.  We use
	$\operatorname{M}_n(\F_q)$ for the algebra of $n\times n$ matrices and
	$\GL_n(\F_q)$ for its group of invertible matrices. The identity matrix is
	$\mathbf I$ and a matrix is \emph{scalar} if it has the form $a\mathbf I$
	and \emph{nonscalar} otherwise.
	For $\mathbf A=(a_{ij})\in\operatorname{M}_n(\F_q)$,
	$\tr\mathbf A=\sum_{i=1}^n a_{ii}$. The notation $\#S$ denotes the
	cardinality of a finite set $S$. 
	
	Let $r$ be a positive integer. Let 
	$	\Tr_{\F_{q^r}/\F_q}(z)=\sum_{i=0}^{r-1}z^{q^i}
	$ and $
	\operatorname{N}_{\F_{q^r}/\F_q}(z)
	=\prod_{i=0}^{r-1}z^{q^i}.
	$
	Write $\F_{q^r}^\times=\F_{q^r}\setminus\{0\}$ and put
	$
	d_r=\gcd(k,q^r-1), $ $
	(\F_{q^r}^\times)^k=\{u^k:u\in\F_{q^r}\setminus\{0\}\}.
	$
	An element $z\in\F_{q^r}$ has \emph{full degree} if
	$[\F_q(z):\F_q]=r$. For $r\ge2$ and $t\in\F_q$, define
	\begin{equation}\label{eq:field-count-definitions}
		\begin{aligned}
			T_r(t)&=\#\{u\in\F_{q^r}:\Tr_{\F_{q^r}/\F_q}(u^k)=t\},\\
			F_r(t)&=\#\{u\in\F_{q^r}:\Tr_{\F_{q^r}/\F_q}(u^k)=t,
			\ [\F_q(u^k):\F_q]=r\}.
		\end{aligned}
	\end{equation}
	
	An \emph{additive character} of $\F_q$ is a map
	$\psi:\F_q\to\mathbb C^\times$ satisfying
	$\psi(a+b)=\psi(a)\psi(b)$, where $\mathbb C^\times$ denotes the nonzero
	complex numbers. Fix such a character that is not identically $1$.
	Over $\F_{q^r}$ we use
	$z\mapsto\psi(\Tr_{\F_{q^r}/\F_q}(z))$.
	A \emph{multiplicative character} is a map
	$\chi:\F_{q^r}^\times\to\mathbb C^\times$ satisfying
	$\chi(uv)=\chi(u)\chi(v)$. The trivial character is denoted by $1$ and
	$\chi^{d_r}=1$ means $\chi(z)^{d_r}=1$ for every $z\ne0$. Set
	\[
	G_r(\chi)=\sum_{z\in\F_{q^r}^\times}
	\chi(z)\psi\bigl(\Tr_{\F_{q^r}/\F_q}(z)\bigr).
	\]
	
	\begin{lemma}[{\cite[Chapter~5]{ref8}}]
		\label{lem:orthogonality}\label{lem:gauss}
	Let $q$ be a prime power. Let $k,r$ be positive integers and $d_r=\gcd(k,q^r-1)$.	For $t\in\F_q$ and $z\in\F_{q^r}^\times$,
		\begin{align}
			\sum_{b\in\F_q}\psi(bt)
			&=\begin{cases}q,&t=0,\\0,&t\ne0,\end{cases}
			\label{eq:orthogonality}\\
			\#\{u\in\F_{q^r}^\times:u^k=z\}
			&=\sum_{\chi^{d_r}=1}\chi(z)
			=\begin{cases}d_r,&z\in(\F_{q^r}^\times)^k,\\0,&\text{otherwise}.
			\end{cases}\label{eq:power-indicator}
		\end{align}
		Moreover, 
		$
		G_r(1)=-1$ and $ |G_r(\chi)|=q^{\frac{r}{2}}
		$  for $\chi\ne1$.
	\end{lemma}
	
	The following lemma counts solutions with both coordinates nonzero.
	\begin{lemma}[{\cite{stichtenoth}}]\label{lem:scalar-bound}
		Let $q$ be a prime power. Let $k,r$ be positive integers and $d_r=\gcd(k,q^r-1)$. For every $a\in\F_{q^r}^\times$,
		\begin{equation}\label{eq:scalar-bound}
			\#\{(u,v):u,v\in\F_{q^r}^\times,\ u^k+v^k=a\}
			\ge q^r+1-3d_r
			-\frac{(d_r-1)(d_r-2)}{2}
			\left\lfloor 2\sqrt{q^r}\right\rfloor.
		\end{equation}
	\end{lemma}
	\begin{lemma}[{\cite{ref8}}]
		\label{lem:scalar-affine}
		Let $q$ be a prime power.	Let $k,r$ be positive integers and
		$d_r=\gcd(k,q^r-1)$. For every
		$a\in\F_{q^r}^\times$,
		\begin{equation}\label{eq:scalar-affine}
			\#\{(u,v):u,v\in\F_{q^r},\ u^k+v^k=a\}
			\ge q^r-(d_r-1)(d_r-2)q^{\frac{r}{2}}
			-(d_r-1).
		\end{equation}
	\end{lemma}
	\begin{lemma}[{\cite{ref5}}]
		\label{lem:trace-bound}
		Let $T_r(t)$ be defined by \eqref{eq:field-count-definitions}. For $r\ge2$ and $t\in\F_q$,
		\begin{equation}\label{eq:trace-all}
			|T_r(t)-q^{r-1}|\le(d_r-1)(1-q^{-1})q^{\frac{r}{2}}.
		\end{equation}
	\end{lemma}
	
	We will also use two standard facts about quadratic polynomials.
	\begin{lemma}[{\cite[Chapters~3 and~5]{ref8}}]\label{lem:quadratics}
		If $q$ is even, $t\in\F_q^\times$ and $b\in\F_q$, then
		$
		x^2-tx+b \text{ is irreducible over } \F_q
		$ if and only if  $
		\Tr_{\F_q/\F_2}(\frac{b}{t^2})=1.
		$
		If $q$ is odd, let $\eta$ be its quadratic character, equal to $1$ on
		nonzero squares, $-1$ on nonsquares and $0$ at zero. For
		$a,b,c\in\F_q$ with $a\ne0$ and $b^2-4ac\ne0$,
		\[
		\sum_{x\in\F_q}\eta(ax^2+bx+c)=-\eta(a).
		\]
	\end{lemma}
	
	Two matrices $\mathbf A,\mathbf B\in\operatorname{M}_n(\F_q)$ are
	\emph{similar}, written $\mathbf A\sim\mathbf B$, if
	$\mathbf B=\mathbf S^{-1}\mathbf A\mathbf S$ for some
	$\mathbf S\in\GL_n(\F_q)$.
	The set of all matrices similar to $\mathbf A$ is its
	\emph{conjugacy class}.
	For a nonconstant monic polynomial $f\in\F_q[x]$, let $\tau(f)$
	be the negative of the coefficient of $x^{\deg f-1}$ in $f$.
	We call $f$ \emph{squarefree} if its irreducible factors over $\F_q$
	are pairwise distinct. For such a polynomial $f$, define
	\begin{equation}\label{Of}
		\mathcal O_f
		=
		\{\mathbf B\in\operatorname{M}_{\deg f}(\F_q):
		\det(x\mathbf I-\mathbf B)=f(x)\}.
	\end{equation}
	This set is a  conjugacy class and
	$\tr\mathbf B=\tau(f)$ for every $\mathbf B\in\mathcal O_f$.
	For two such polynomials $f,g$ of the same degree, put
	$
	\mathcal O_f+\mathcal O_g
	=
	\{\mathbf B+\mathbf C:
	\mathbf B\in\mathcal O_f,\ \mathbf C\in\mathcal O_g\}.
	$
	For vectors $\mathbf v_1,\ldots,\mathbf v_s\in\F_q^n$, write
	\[
	\operatorname{span}\{\mathbf v_1,\ldots,\mathbf v_s\}
	=
	\left\{
	\sum_{i=1}^s a_i\mathbf v_i:
	a_1,\ldots,a_s\in\F_q
	\right\}.
	\]
	For $\mathbf D\in\operatorname{M}_n(\F_q)$, a nonzero vector
	$\mathbf c\in\F_q^n$ is a \emph{cyclic vector for $\mathbf D$} if
	$(\mathbf c,\mathbf D\mathbf c,\ldots,\mathbf D^{n-1}\mathbf c)$
	is a basis of $\F_q^n$. 
	
	\begin{lemma}[{\cite{ref5}}]\label{lem:cover}
		Let $n\ge2$, let $f,g\in\F_q[x]$ be monic irreducible polynomials of
		degrees $n,n-1$, respectively and let $\lambda\in\F_q$ satisfy
		$g(\lambda)\ne0$. If $\mathbf A\in\operatorname{M}_n(\F_q)$ is nonscalar,
		\[
		\tr\mathbf A=\tau(f)+\lambda+\tau(g),
		\qquad q>2\ \text{or}\ n=2\ \text{or}\ n\ge5,
		\]
		then $\mathbf A\in\mathcal O_f+\mathcal O_{(x-\lambda)g}$.
	\end{lemma}
	
	%	\begin{lemma}[{\cite{ref4}}]\label{lem:class-count}
		%		Let $n\ge2$, let $f,g\in\F_q[x]$ be monic irreducible polynomials of
		%		degrees $n,n-1$, respectively and let $\lambda\in\F_q$ satisfy
		%		$g(\lambda)\ne0$. For every nonscalar
		%		$\mathbf A\in\operatorname{M}_n(\F_q)$ with
		%		$\tr\mathbf A=\tau(f)+\lambda+\tau(g)$,
		%		\begin{equation}\label{eq:class-estimate}
			%			\left|
			%			\#\{(\mathbf B,\mathbf C)\in
			%			\mathcal O_f\times\mathcal O_{(x-\lambda)g}:\mathbf B+\mathbf C=\mathbf A\}
			%			-q^{(n-1)^2}\right|
			%			\le42q^{(n-1)^2-1}.
			%		\end{equation}
		%	\end{lemma}
	
The following lemma will be used in the matrix constructions.
	\begin{lemma}[{\cite{ref4}}]\label{lem:class-fiber}
		Let $m\ge1$ and $\mathbf c\in\F_q^m\setminus\{\mathbf0\}$.
		\begin{enumerate}
			\item If $\mathbf c$ is cyclic for
			$\mathbf R\in\operatorname{M}_m(\F_q)$, then for every monic
			$g\in\F_q[x]$ of degree $m$, there is exactly one row
			$\mathbf u\in\F_q^{1\times m}$ such that
			\[
			\mathbf S=\mathbf R+\mathbf c\mathbf u,
			\qquad \det(x\mathbf I-\mathbf S)=g(x).
			\]
			Moreover, $\mathbf c$ is cyclic for $\mathbf S$.
			
			\item Let $n=m+1$ and suppose
			\[
			\mathbf A=\begin{pmatrix}a&\mathbf b\\\mathbf c&\mathbf D\end{pmatrix}
			\in\operatorname{M}_n(\F_q),
			\]
			where $\mathbf b\in\F_q^{1\times m}$ and
			$\mathbf D\in\operatorname{M}_m(\F_q)$.
			Let $f\in\F_q[x]$ be monic of degree $n$ and let
			$\lambda\in\F_q$ and $\mathbf S\in\operatorname{M}_m(\F_q)$
			satisfy
			\[
			\tau(f)+\lambda+\tr\mathbf S=\tr\mathbf A.
			\]
			If $\mathbf c$ is cyclic for $\mathbf D-\mathbf S$, there is
			exactly one row $\mathbf v\in\F_q^{1\times m}$ such that
			\[
			\det\left(x\mathbf I-
			\left(\mathbf A-
			\begin{pmatrix}\lambda&\mathbf v\\\mathbf0&\mathbf S\end{pmatrix}
			\right)\right)=f(x).
			\]
			If $f$ is irreducible and $\mathbf c$ is not cyclic for
			$\mathbf D-\mathbf S$, no such row exists.
		\end{enumerate}
	\end{lemma}
	
	For $u\in\F_{q^r}$, let
	$\mathbf M_u\in\operatorname{M}_r(\F_q)$ be the matrix of the linear map
	$z\mapsto uz$ with respect to a fixed $\F_q$-basis of $\F_{q^r}$.
	The following lemma records this standard realization.
	\begin{lemma}[\cite{ref4}]\label{lem:power-roots}
		For $u,v\in\F_{q^r}$,
		\begin{equation}\label{eq:multiplication-matrices}
			\begin{gathered}
				\mathbf M_{u+v}=\mathbf M_u+\mathbf M_v,\qquad
				\mathbf M_{uv}=\mathbf M_u\mathbf M_v,\qquad \mathbf M_1=\mathbf I,\\
				\tr\mathbf M_u=\Tr_{\F_{q^r}/\F_q}(u),\qquad
				\det\mathbf M_u=\operatorname{N}_{\F_{q^r}/\F_q}(u).
			\end{gathered}
		\end{equation}
		If $\alpha\in(\F_{q^r}^\times)^k$ has full degree and $f$ is its minimal
		polynomial, then $\mathbf M_\alpha\in\mathcal O_f$ and every matrix
		in $\mathcal O_f$ has exactly $d_r$ invertible $k$-th roots.
		In particular, let $n\ge2$ and let $f,g$ be the minimal
		polynomials of full-degree elements
		$\alpha\in(\F_{q^n}^\times)^k$ and
		$\beta\in(\F_{q^{n-1}}^\times)^k$, respectively. If
		$ \lambda\in(\F_q^\times)^k$ and $g(\lambda)\ne0$, then, for every
		$\mathbf B\in\mathcal O_f$ and
		$\mathbf C\in\mathcal O_{(x-\lambda)g}$,
		\begin{equation}\label{eq:root-multiplicities}
			\begin{aligned}
				\#\{\mathbf X\in\GL_n(\F_q):\mathbf X^k=\mathbf B\}&=d_n,\\
				\#\{\mathbf Y\in\GL_n(\F_q):\mathbf Y^k=\mathbf C\}&=d_1d_{n-1}.
			\end{aligned}
		\end{equation}
	\end{lemma}
	
	\begin{lemma}[{\cite{zelinsky}}]\label{lem:zelinsky}
		If $n\ge2$, every matrix in $\operatorname{M}_n(\F_q)$ is a sum of two
		invertible matrices.
	\end{lemma}
	
	\section{Proof of Theorem~\ref{thm:existence}}\label{sec:existence}
	
	We first derive the finite-field estimates and the low-dimensional constructions used in the proof.
	
	\begin{lemma}\label{lem:field-counts}
		Let $q$ be a prime power and let $k\ge1$ be an integer. For each
		integer $r\ge2$, put $d_r=\gcd(k,q^r-1)$ and let $T_r(t)$ and
		$F_r(t)$ be defined by~\eqref{eq:field-count-definitions}.
		For every $t\in\F_q$,
		\begin{equation}\label{eq:full-all}
			F_r(t)>q^{r-1}-2d_rq^{\frac{r}{2}}.
		\end{equation}
		For every $t\in\F_q^\times$,
		\begin{equation}\label{eq:trace-nonzero}
			|T_r(t)-q^{r-1}|\le(d_r-1)q^{\frac{r-1}{2}}.
		\end{equation}
		In degree two, with $e=\gcd(d_2,q+1)$, we also have
		\begin{equation}\label{eq:full-two-refined}
			F_2(t)\ge q-(d_2-e)\sqrt q-d_2-e+1
			\qquad(t\in\F_q^\times).
		\end{equation}
		Consequently, $F_2(t)>0$ for $t\ne0$ if $d_2<\sqrt q$.
		Moreover, $F_r(t)>0$ whenever $r\ge3$, $t\ne0$ and $d_r\le q-1$.
		If $d_5<q^{\frac{3}{2}}$, then $F_5(t)>0$ for every $t\in\F_q$.
		Finally, if $d_r<q^{\frac{r}{2}}$, then there exists
		$u\in\F_{q^r}^\times$ such that $[\F_q(u^k):\F_q]=r$.
	\end{lemma}
	
	\begin{proof}
		For $b\in\F_q^\times$, by
		Lemma~\ref{lem:orthogonality}, we have 
		\[
		\begin{aligned}
			\sum_{u\in\F_{q^r}}\psi\bigl(b\Tr_{\F_{q^r}/\F_q}(u^k)\bigr)
			&=1+\sum_{z\in\F_{q^r}^\times}
			\left(\sum_{\chi^{d_r}=1}\chi(z)\right)
			\psi\bigl(\Tr_{\F_{q^r}/\F_q}(bz)\bigr)\\
			&=1+\sum_{\chi^{d_r}=1}
			\overline{\chi(b)}G_r(\chi)\\
			&=\sum_{\substack{\chi^{d_r}=1\\\chi\ne1}}
			\overline{\chi(b)}G_r(\chi).
		\end{aligned}
		\]
		By additive orthogonality, for each $u\in\F_{q^r}$,
		\[
		\frac1q\sum_{b\in\F_q}
		\psi\bigl(b(\Tr_{\F_{q^r}/\F_q}(u^k)-t)\bigr)
		=
		\begin{cases}
			1,&\Tr_{\F_{q^r}/\F_q}(u^k)=t,\\
			0,&\Tr_{\F_{q^r}/\F_q}(u^k)\ne t.
		\end{cases}
		\]
		Hence we obtain
		\[
		\begin{aligned}
			T_r(t)
			&=\frac1q\sum_{u\in\F_{q^r}}\sum_{b\in\F_q}
			\psi\bigl(b(\Tr_{\F_{q^r}/\F_q}(u^k)-t)\bigr)\\
			&=\frac1q\sum_{b\in\F_q}\psi(-bt)
			\sum_{u\in\F_{q^r}}\psi\bigl(b\Tr_{\F_{q^r}/\F_q}(u^k)\bigr).
		\end{aligned}
		\]
		Thus 
		\begin{equation}\label{eq:trace-expansion}
			T_r(t)-q^{r-1}
			=\frac1q\sum_{\substack{\chi^{d_r}=1\\\chi\ne1}}G_r(\chi)
			\sum_{b\in\F_q^\times}\overline{\chi(b)}\psi(-bt).
		\end{equation}
		For $t\ne0$, the substitution $a=-bt$ gives
		\[
		\begin{aligned}
			\sum_{b\in\F_q^\times}\overline{\chi(b)}\psi(-bt)
			=\sum_{a\in\F_q^\times}
			\overline{\chi((-t)^{-1}a)}\psi(a)
			=\chi(-t)\sum_{a\in\F_q^\times}
			\overline{\chi(a)}\psi(a).
		\end{aligned}
		\]
		Since $|\chi(-t)|=1$, we obtain
		\[
		\left|\sum_{b\in\F_q^\times}\overline{\chi(b)}\psi(-bt)\right|
		= 	\left|
		\sum_{a\in\F_q^\times}\overline{\chi(a)}\psi(a)
		\right|=\begin{cases}
			1,&\chi(a)=1\text{ for every }a\in\F_q^\times,\\
			\sqrt q,&\text{otherwise}.
		\end{cases}
		\]
		There are $d_r-1$ nontrivial characters in~\eqref{eq:trace-expansion}.
		Thus Lemma~\ref{lem:gauss} implies
		\[
		|T_r(t)-q^{r-1}|
		\le\frac1q(d_r-1)q^{\frac{r}{2}}\sqrt q
		=(d_r-1)q^{\frac{r-1}{2}},
		\]
		proving~\eqref{eq:trace-nonzero}.
		
		Let 
		$
		\mathcal D_r
		=\bigcup_{\substack{j\mid r\\j<r}}\F_{q^j}.
		$
		Since $u^k=0$ holds only for $u=0$ and $d_r\ge1$,
		\eqref{eq:power-indicator} gives
		$
		\#\{u\in\F_{q^r}:u^k=z\}\le d_r
		$ where $z\in\F_{q^r}.$
		Consequently, the definitions of $T_r(t)$ and $F_r(t)$ in \eqref{eq:field-count-definitions} imply
		\[
		\begin{aligned}
			T_r(t)-F_r(t)
			&=\#\{u\in\F_{q^r}:\Tr_{\F_{q^r}/\F_q}(u^k)=t,\ u^k\in\mathcal D_r\}\\
			&=\sum_{\substack{z\in\mathcal D_r\\\Tr_{\F_{q^r}/\F_q}(z)=t}}
			\#\{u\in\F_{q^r}:u^k=z\}\\
			&\le d_r\,\#\{z\in\mathcal D_r:\Tr_{\F_{q^r}/\F_q}(z)=t\}
			\le d_r\,\#\mathcal D_r.
		\end{aligned}
		\]
		We next prove that
		$
		\#\mathcal D_r\le(1+q^{-1})q^{\frac{r}{2}}.
		$
		If $r$ is odd, every proper divisor of $r$ is at most
		$\frac{r-1}{2}$. Hence
		\[
		\begin{aligned}
			\#\mathcal D_r
			\le\sum_{\substack{j\mid r\\j<r}}q^j
			\le\sum_{j=1}^{\frac{r-1}{2}}q^j
			=\frac{q^{\frac{r+1}{2}}-q}{q-1}
			<\frac{q}{q-1}q^{\frac{r-1}{2}}
			\le2q^{\frac{r-1}{2}}
			\le(1+q^{-1})q^{\frac{r}{2}}.
		\end{aligned}
		\]
		If $r\ge8$ is even, a proper divisor $j\ne\frac{r}{2}$ satisfies
		$j\le\frac{r}{2}-1$. If $j=\frac{r}{2}-1,$ then
		$j\mid(r-2j)=2$, which is impossible since
		$j=\frac{r}{2}-1\ge3$.
	Thus $j\le\frac{r}{2}-2$ and
	$
	\begin{aligned}
		\#\mathcal D_r
		\le q^{\frac{r}{2}}
		+\sum_{j=1}^{\frac{r}{2}-2}q^j
		<q^{\frac{r}{2}}
		+\frac{q^{\frac{r}{2}-1}}{q-1}
		\le(1+q^{-1})q^{\frac{r}{2}}.
	\end{aligned}
	$
		For the remaining even degrees, using
		$\F_{q^2}\cap\F_{q^3}=\F_q$, we obtain
		\[
		\begin{aligned}
			\#\mathcal D_2
			&=\#\F_q=q\le q+1,\\
			\#\mathcal D_4
			&=\#\F_{q^2}=q^2\le q^2+q,\\
			\#\mathcal D_6
			&=\#(\F_{q^2}\cup\F_{q^3})
			=q^3+q^2-q\le q^3+q^2.
		\end{aligned}
		\]
		This proves the bound for every $r\ge2$.
		By \eqref{eq:trace-all}, we obtain
		\[
		\begin{aligned}
			F_r(t)
			&\ge T_r(t)-d_r\,\#\mathcal D_r\\
			&\ge q^{r-1}
			-(d_r-1)(1-q^{-1})q^{\frac{r}{2}}
			-d_r(1+q^{-1})q^{\frac{r}{2}}\\
			&=q^{r-1}
			-\left(2d_r-1+\frac1q\right)q^{\frac{r}{2}}\\
			&>q^{r-1}-2d_rq^{\frac{r}{2}},
		\end{aligned}
		\]
		where the last inequality uses $q>1$.
		This proves~\eqref{eq:full-all} for every $t\in\F_q$.
		
		For $r=2,3$ and $t\ne0$, we have $\mathcal D_r=\F_q$ and
		$\Tr_{\F_{q^r}/\F_q}(z)=rz$ for $z\in\F_q$.
		Since $rz=t$ has at most one solution in $\F_q$, the preceding
		counting argument gives
		\[
		\begin{aligned}
			F_r(t)
			\ge T_r(t)-d_r\,\#\{z\in\F_q:rz=t\}
			\ge T_r(t)-d_r.
		\end{aligned}
		\]
		Now choose a generator $\theta$ of
		$\F_{q^2}^\times$ and recall that $e=\gcd(d_2,q+1)$.
		Since $\theta^{q+1}$ generates $\F_q^\times$,
		$
		\chi(a)=1\text{ for every }a\in\F_q^\times
		$ if and only if $
		\chi(\theta^{q+1})=1.
		$
		A multiplicative character $\chi$ of $\F_{q^2}^\times$ is uniquely
		determined by $\chi(\theta)$, which can be any $(q^2-1)$st root of unity.
		Moreover,
		$
		\chi(\theta)^{d_2}=\chi(\theta)^{q+1}=1
		$ if and only if $
		\chi(\theta)^e=1.
		$
		As $e\mid q^2-1$, it follows that
		\[
		\#\{\chi:\chi^{d_2}=1,\ \chi(\theta^{q+1})=1\}=e.
		\]
		Thus, among the $d_2-1$ nontrivial characters in
		\eqref{eq:trace-expansion}, exactly $e-1$ satisfy
		$\chi(a)=1$ for every $a\in\F_q^\times$ and the remaining
		$d_2-e$ do not. For $t\ne0$,  Lemma~\ref{lem:gauss} and \eqref{eq:trace-expansion} therefore give
		\[
		\begin{aligned}
			|T_2(t)-q| &= \frac1q|\sum_{\substack{\chi^{d_2}=1\\\chi\ne1}}G_2(\chi)
			\sum_{b\in\F_q^\times}\overline{\chi(b)}\psi(-bt)| \\
			&\le\frac{1}{q}
			\bigl((e-1)q+(d_2-e)q\sqrt q\bigr)\\
			&=(e-1)+(d_2-e)\sqrt q.
		\end{aligned}
		\]
		Consequently,
		\[
		F_2(t)\ge T_2(t)-d_2
		\ge q-(d_2-e)\sqrt q-d_2-e+1,
		\]
		which proves~\eqref{eq:full-two-refined}.
		Since
		\[
		\begin{aligned}
			q-(d_2-e)\sqrt q-d_2-e+1
			=(\sqrt q-d_2)(\sqrt q+1)
			+(e-1)(\sqrt q-1)
			\ge(\sqrt q-d_2)(\sqrt q+1),
		\end{aligned}
		\]
		we have $F_2(t)>0$ whenever $d_2<\sqrt q$ and $t\ne0$.
		For $r=3$, $t\ne0$ and $d_3\le q-1$, ~\eqref{eq:trace-nonzero} yields
		\[
		\begin{aligned}
			F_3(t)
			\ge T_3(t)-d_3
			\ge q^2-(d_3-1)q-d_3
			=(q-d_3)(q+1)>0
		\end{aligned}.
		\] 
		
		Now suppose that $r\ge4$, $t\ne0$ and $d_r\le q-1$.
		For each proper divisor $j$ of $r$ and each $z\in\F_{q^j}$,
		the identity $z^{q^j}=z$ gives
		\[
		\begin{aligned}
			\Tr_{\F_{q^r}/\F_q}(z)
			=\sum_{i=0}^{r-1}z^{q^i}
			=\frac{r}{j}\sum_{i=0}^{j-1}z^{q^i}
			=\frac{r}{j}\,\Tr_{\F_{q^j}/\F_q}(z).
		\end{aligned}
		\]
		Consequently,
		\[
		\#\{z\in\F_{q^j}:\Tr_{\F_{q^r}/\F_q}(z)=t\}
		=\begin{cases}
			0,&p\mid\frac{r}{j},\\
			q^{j-1},&p\nmid\frac{r}{j}.
		\end{cases}
		\]
		Using the definition of $\mathcal D_r$ and the fact that every proper
		divisor $j$ satisfies $j\le\lfloor\frac{r}{2}\rfloor$, we obtain
		\[
		\begin{aligned}
			\#\{z\in\mathcal D_r:\Tr_{\F_{q^r}/\F_q}(z)=t\}
			\le\sum_{\substack{j\mid r\\j<r}}q^{j-1}
			\le\sum_{j=1}^{\lfloor\frac{r}{2}\rfloor}q^{j-1}
			=\frac{q^{\lfloor\frac{r}{2}\rfloor}-1}{q-1}.
		\end{aligned}
		\]
		Combining this with~\eqref{eq:trace-nonzero} and $d_r\le q-1$ gives
		\[
		\begin{aligned}
			F_r(t)
			&\ge T_r(t)
			-d_r\,\#\{z\in\mathcal D_r:\Tr_{\F_{q^r}/\F_q}(z)=t\}\\
			&\ge q^{r-1}-(d_r-1)q^{\frac{r-1}{2}}
			-d_r\frac{q^{\lfloor\frac{r}{2}\rfloor}-1}{q-1}\\
			&\ge q^{r-1}-(q-2)q^{\frac{r-1}{2}}
			-q^{\lfloor\frac{r}{2}\rfloor}+1\\
			&\ge q^{\frac{r-1}{2}}
			\left(q^{\frac{r-1}{2}}-q+2-\sqrt q\right)+1>0.
		\end{aligned}
		\]
		%The last line uses
		%$q^{\lfloor\frac{r}{2}\rfloor}\le q^{\frac{r}{2}}
		%=\sqrt q\,q^{\frac{r-1}{2}}$ and
		%\[
		%q^{\frac{r-1}{2}}-q+2-\sqrt q
		%\ge q^{\frac{3}{2}}-q+2-\sqrt q
		%=(q-1)(\sqrt q-1)+1>0.
		%\]
		For $r=5$, we have $\mathcal D_5=\F_q$. Thus, for every
		$t\in\F_q$, \eqref{eq:trace-all}
		gives
		\[
		\begin{aligned}
			F_5(t)
			&\ge T_5(t)-d_5q\\
			&\ge q^4-(d_5-1)\left(1-\frac{1}{q}\right)
			q^{\frac{5}{2}}-d_5q\\
			&\ge q^4-(d_5-1)q^{\frac{5}{2}}-d_5q\\
			&=q\left(q^{\frac{3}{2}}-d_5\right)
			\left(q^{\frac{3}{2}}+1\right).
		\end{aligned}
		\]
		Hence $F_5(t)>0$ for every $t\in\F_q$ if $d_5<q^{\frac{3}{2}}$.
		
		Finally, choose a generator $u$ of $\F_{q^r}^\times$ and assume
		that $d_r<q^{\frac{r}{2}}$. The multiplicative order of $u^k$ is $\frac{q^r-1}{d_r}$, which satisfies
		\[
		\frac{q^r-1}{d_r}
		>\frac{q^r-1}{q^{\frac{r}{2}}}
		=q^{\frac{r}{2}}-q^{-\frac{r}{2}}
		>q^{\frac{r}{2}}-1.
		\]
		If $[\F_q(u^k):\F_q]=j<r$, then $j\mid r$,
		$j\le\frac{r}{2}$ and $u^k\in\F_{q^j}^\times$. It follows that
		\[
		\frac{q^r-1}{d_r}\le q^j-1\le q^{\frac{r}{2}}-1,
		\]
		a contradiction. Therefore $[\F_q(u^k):\F_q]=r$.
	\end{proof}
	\begin{lemma}\label{lem:two-dimensional}
		Let $q$ be a prime power of characteristic $p$.	Let $\mathbf A\in\operatorname{M}_2(\F_q)$ be nonscalar and suppose
		$p\nmid k$. Then $N_k(\mathbf A)>0$ in either of the following cases:
		\begin{enumerate}
			\item $\tr\mathbf A=a_1+a_2+b_1+b_2$ for some $a_i,b_i\in (\F_q^\times)^k$;
			\item there exist $h\in (\F_q^\times)^k$ and
			$\alpha\in(\F_{q^2}^{\times})^k\setminus\F_q$ such that
			$\Tr_{\F_{q^2}/\F_q}(\alpha)=\tr\mathbf A-2h$.
		\end{enumerate}
	\end{lemma}
	\begin{proof}
		%	For $\mathbf S,\mathbf X,\mathbf Y\in\GL_2(\F_q)$,
		%$
		%	(\mathbf S\mathbf X\mathbf S^{-1})^k
		%	+(\mathbf S\mathbf Y\mathbf S^{-1})^k
		%	=\mathbf S(\mathbf X^k+\mathbf Y^k)\mathbf S^{-1}.
		%$
		%	Since conjugation preserves invertibility, it suffices to express a
		%	matrix similar to $\mathbf A$ as a sum of two invertible $k$-th powers.
		
		There exists $\mathbf u\in\F_q^2$ such that
		$\mathbf u,\mathbf A\mathbf u$ are linearly independent.
		In case~(1), set
		$
		\mathbf S=
		\bigl(\mathbf u,\mathbf A\mathbf u-(a_1+b_1)\mathbf u\bigr)
		\in\GL_2(\F_q).
		$
		The Cayley--Hamilton identity
		$
		\mathbf A^2-(\tr\mathbf A)\mathbf A
		+(\det\mathbf A)\mathbf I=\mathbf0
		$
		and $\tr\mathbf A=a_1+a_2+b_1+b_2$ give
		\begin{equation}\label{eq:triangular-split}
			\mathbf S^{-1}\mathbf A\mathbf S
			=\begin{pmatrix}
				a_1+b_1&z\\
				1&a_2+b_2
			\end{pmatrix}
			=\begin{pmatrix}
				a_1&z\\
				0&a_2
			\end{pmatrix}
			+\begin{pmatrix}
				b_1&0\\
				1&b_2
			\end{pmatrix},
		\end{equation}
		where $z=(a_1+b_1)(a_2+b_2)-\det\mathbf A$.
		
		Let $\mathbf B$ be either triangular summand in
		\eqref{eq:triangular-split}. If its diagonal entries are distinct,
		write them as $a^k,b^k$ with $a,b\in\F_q^\times$.
		The two distinct eigenvalues give a matrix $\mathbf P\in\GL_2(\F_q)$
		such that
		\[
		\begin{aligned}
			\mathbf B
			=\mathbf P
			\begin{pmatrix}
				a^k&0\\
				0&b^k
			\end{pmatrix}
			\mathbf P^{-1}
			=\left(
			\mathbf P
			\begin{pmatrix}
				a&0\\
				0&b
			\end{pmatrix}
			\mathbf P^{-1}
			\right)^k.
		\end{aligned}
		\]
		The displayed root has determinant $ab\ne0$.
		If the diagonal entries coincide, write
		$\mathbf B=a^k\mathbf I+\mathbf N$, where $a\in\F_q^\times$
		and $\mathbf N^2=\mathbf0$.
		Since $p\nmid k$, we have $ka^{k-1}\ne0$ and the binomial formula gives
		\begin{equation}\label{eq:nilpotent-root}
			\begin{aligned}
				\left(a\mathbf I+\frac{1}{ka^{k-1}}\mathbf N\right)^k
				=a^k\mathbf I
				+ka^{k-1}\frac{1}{ka^{k-1}}\mathbf N
				=a^k\mathbf I+\mathbf N.
			\end{aligned}
		\end{equation}
		This root is triangular with diagonal entries $a$, so its determinant
		is $a^2\ne0$. Thus both summands in~\eqref{eq:triangular-split}
		have invertible $k$-th roots, proving case~(1).
		
		In case~(2), put
		$
		\mathbf D=\mathbf A-h\mathbf I
		$ and $
		\mathbf S=(\mathbf u,\mathbf D\mathbf u).
		$
		Since $\mathbf D\mathbf u=\mathbf A\mathbf u-h\mathbf u$,
		the columns of $\mathbf S$ are linearly independent.
		It can be verified that 
		$
		\mathbf S^{-1}\mathbf D\mathbf S
		=\begin{pmatrix}
			0&-\det\mathbf D\\
			1&\tr\mathbf D
		\end{pmatrix}$ and $
		\tr\mathbf D=\tr\mathbf A-2h
		=\Tr_{\F_{q^2}/\F_q}(\alpha).
		$
		Define
		$
		\mathbf N=
		\begin{pmatrix}
			0&\operatorname{N}_{\F_{q^2}/\F_q}(\alpha)-\det\mathbf D\\
			0&0
		\end{pmatrix}.
		$
		Let $	\mathbf B=\mathbf S^{-1}\mathbf D\mathbf S-\mathbf N
		=\begin{pmatrix}
			0&-\operatorname{N}_{\F_{q^2}/\F_q}(\alpha)\\
			1&\Tr_{\F_{q^2}/\F_q}(\alpha)
		\end{pmatrix}.$	Then
		\begin{equation}\label{eq:nilpotent-adjustment}
			\begin{gathered}
				\mathbf S^{-1}\mathbf A\mathbf S
				=\mathbf B+(h\mathbf I+\mathbf N).
			\end{gathered}
		\end{equation}
		Since $\alpha\notin\F_q$, the pair $(1,\alpha)$ is an
		$\F_q$-basis of $\F_{q^2}$. Moreover,
		\[
		\alpha^2
		=(\alpha+\alpha^q)\alpha-\alpha^{q+1}
		=\Tr_{\F_{q^2}/\F_q}(\alpha)\alpha
		-\operatorname{N}_{\F_{q^2}/\F_q}(\alpha).
		\]
		Thus $\mathbf B$ is the matrix of multiplication by $\alpha$
		with respect to this basis and hence $\mathbf B\sim\mathbf M_\alpha$.
		Since  $\alpha\in(\F_{q^2}^\times)^k$, Lemma~\ref{lem:power-roots}
		shows that $\mathbf B$ has an invertible $k$-th root.
		Finally, write $h=a^k$ with $a\in\F_q^\times$.
		Equation~\eqref{eq:nilpotent-root} gives an invertible $k$-th root of
		$h\mathbf I+\mathbf N$.
		The decomposition~\eqref{eq:nilpotent-adjustment} and similarity
		invariance now yield $N_k(\mathbf A)>0$.
	\end{proof}
	
	\begin{lemma}\label{lem:quadratic-boundary}
		Let $q_0\ge3$ be a  power of a prime $p$. Let $q=q_0^2$ and $k=q_0+1$.
		Then $N_k(\mathbf A)>0$ for every nonscalar
		$\mathbf A\in\operatorname{M}_2(\F_q)$.
	\end{lemma}
	
	\begin{proof}
		Fix a nonscalar matrix $\mathbf A\in\operatorname{M}_2(\F_q)$.
		It is clear that 
		\begin{equation}\label{eq:norm-power-group}
			\begin{aligned}
				(\F_q^\times)^k&=\F_{q_0}^\times,\\
				(\F_{q^2}^\times)^k
				&=\{z\in\F_{q^2}^\times:
				\operatorname{N}_{\F_{q^2}/\F_q}(z)\in\F_{q_0}^\times\}.
			\end{aligned}
		\end{equation}
		%		The first equality follows because the cyclic group $\F_q^\times$
		%		has a unique subgroup of order
		%		\[
		%		\frac{q-1}{q_0+1}=q_0-1.
		%		\]
		%		For the second equality, an element $z\in\F_{q^2}^\times$ belongs to
		%		$(\F_{q^2}^\times)^k$ if and only if
		%		$z^{\frac{q^2-1}{q_0+1}}=1$.
		%		Since
		%		\[
		%		\operatorname{N}_{\F_{q^2}/\F_q}(z)^{q_0-1}
		%		=z^{(q+1)(q_0-1)}
		%		=z^{\frac{q^2-1}{q_0+1}},
		%		\]
		%		this holds if and only if
		%		$\operatorname{N}_{\F_{q^2}/\F_q}(z)\in\F_{q_0}^\times$.
		%		
		Recall that $
		F_2(t)=
		\#\left\{
		u\in\mathbb F_{q^2}:
		\Tr_{\mathbb F_{q^2}/\mathbb F_q}(u^k)=t,\ 
		[\mathbb F_q(u^k):\mathbb F_q]=2
		\right\}.
		$ By~\eqref{eq:norm-power-group}, for $t\in\F_q$, we have $F_2(t)>0$
		if and only if $x^2-tx+b$ is irreducible over $\F_q$ for some
		$b\in\F_{q_0}^\times$.
		Indeed, for $\alpha\in\F_{q^2}\setminus\F_q$, its minimal polynomial is
		\[
		(x-\alpha)(x-\alpha^q)
		=x^2-\Tr_{\F_{q^2}/\F_q}(\alpha)x
		+\operatorname{N}_{\F_{q^2}/\F_q}(\alpha),
		\]
		and every irreducible quadratic over $\F_q$ has its roots in $\F_{q^2}$.
		Suppose first that $p=2$.
		If $t\in\F_{q_0}$, then every polynomial $x^2-tx+b$ with
		$b\in\F_{q_0}^\times$ splits over $\F_q$, so $F_2(t)=0$.
		If $t\notin\F_{q_0}$, Lemma~\ref{lem:quadratics} shows that
		$x^2-tx+b$ is irreducible over $\F_q$ if and only if
		$
		\Tr_{\F_q/\F_2}\left(\frac{b}{t^2}\right)=1.
		$
		By transitivity of the field trace,
		\[
		\Tr_{\F_q/\F_2}\left(\frac{b}{t^2}\right)
		=\Tr_{\F_{q_0}/\F_2}
		\left(b\left(\frac{1}{t^2}+\frac{1}{t^{2q_0}}\right)\right).
		\]
		Since $t^{q_0}\ne t$, the coefficient satisfies
		\[
		\frac{1}{t^2}+\frac{1}{t^{2q_0}}
		=\left(\frac{1}{t}+\frac{1}{t^{q_0}}\right)^2
		\in\F_{q_0}^\times.
		\]
		Multiplication by this coefficient is a bijection of $\F_{q_0}$.
		The trace therefore equals $1$ for exactly $\frac{q_0}{2}$ values
		of $b\in\F_{q_0}$, all of which are nonzero.
		Consequently, $F_2(t)>0$ if and only if $t\notin\F_{q_0}$.
		
		Now suppose that $p\ne2$.
		Let $\eta$ and $\eta_{q_0}$ denote the quadratic characters of
		$\F_q$ and $\F_{q_0}$, respectively, with the convention of
		Lemma~\ref{lem:quadratics}.
		These characters satisfy
		$
		\eta(z)=\eta_{q_0}(z^{q_0+1})
		$ for $z\in\F_q.
		$
		In particular, every nonzero element of $\F_{q_0}$ is a square in
		$\F_q$. The polynomial $x^2-tx+b$ is irreducible over $\F_q$
		if and only if $\eta(t^2-4b)=-1$.
		Thus, if $t^2\in\F_{q_0}$, every discriminant $t^2-4b$ is a square
		or zero in $\F_q$ and $F_2(t)=0$.	
		If $t^2\notin\F_{q_0}$, then Lemma \ref{lem:quadratics} gives 
		\[
		\begin{aligned}
			\sum_{b\in\F_{q_0}}\eta(t^2-4b)
			&=\sum_{b\in\F_{q_0}}
			\eta_{q_0}\bigl((t^2-4b)(t^{2q_0}-4b)\bigr)\\
			&=\sum_{b\in\F_{q_0}}
			\eta_{q_0}\bigl(
			16b^2-4(t^2+t^{2q_0})b+t^{2q_0+2}\bigr)\\
			&=-1.
		\end{aligned}
		\]
		Here the discriminant of the quadratic polynomial in $b$ is
		$
		16(t^2-t^{2q_0})^2\ne0.
		$
		Moreover, $t^2-4b\ne0$ for every $b\in\F_{q_0}$
		and the term at $b=0$ satisfies $\eta(t^2)=1$. Hence
		\[
		\begin{aligned}
			\#\{b\in\F_{q_0}^\times:\eta(t^2-4b)=-1\}
			=\frac{1}{2}
			\left(q_0-\sum_{b\in\F_{q_0}}\eta(t^2-4b)\right)
			=\frac{q_0+1}{2}>0.
		\end{aligned}
		\]
		Consequently, $F_2(t)>0$ if and only if $t^2\notin\F_{q_0}$.
		
		If $\tr\mathbf A\in\F_{q_0}$, choose
		$a_1\in\F_{q_0}\setminus\{0,\tr\mathbf A\}$, which is possible
		because $q_0\ge3$. Then
		\[
		\tr\mathbf A
		=a_1+(\tr\mathbf A-a_1)+1+(-1),
		\]
		and all four summands belong to $\F_{q_0}^\times$.
		Lemma~\ref{lem:two-dimensional}(1) therefore gives $N_k(\mathbf A)>0$.
		Suppose instead that $\tr\mathbf A\notin\F_{q_0}$.
		If $p=2$, take $h=1\in (\F_q^\times)^k$. Then
		$\tr\mathbf A-2h=\tr\mathbf A\notin\F_{q_0}$, so
		$F_2(\tr\mathbf A-2h)>0$.
		If $p\ne2$, then $\tr\mathbf A-2h\notin\F_{q_0}$ for every $h\in (\F_q^\times)^k$.
		Its square belongs to $\F_{q_0}$ if and only if
		\[
		(\tr\mathbf A-2h)^{q_0}=-(\tr\mathbf A-2h),
		\]
		which holds if and only if
		$
		4h=\tr\mathbf A+(\tr\mathbf A)^{q_0}.
		$
		Since $4\ne0$, at most one $h\in (\F_q^\times)^k$ satisfies this equation.
		As $\#(\F_q^\times)^k=q_0-1\ge2$, we can choose $h\in (\F_q^\times)^k$ such that
		$(\tr\mathbf A-2h)^2\notin\F_{q_0}$ and hence
		$F_2(\tr\mathbf A-2h)>0$.
		
		In either characteristic, the definition of $F_2$ now gives an element
		$\alpha\in(\F_{q^2}^\times)^k\setminus\F_q$ such that
		$
		\Tr_{\F_{q^2}/\F_q}(\alpha)=\tr\mathbf A-2h.
		$
		Lemma~\ref{lem:two-dimensional}(2) therefore gives $N_k(\mathbf A)>0$.
	\end{proof}
	
	\begin{lemma}\label{lem:binary}
		Let $m\in\{2,3\}$, let $\mathbf D\in\operatorname{M}_m(\F_2)$
		and let $\mathbf c\in\F_2^m\setminus\{\mathbf0\}$.
		Let $f\in\F_2[x]$ be monic and irreducible of degree $m$. Let $\mathcal O_f$ be defined by \eqref{Of}.
		Then there exists $\mathbf B\in\mathcal O_f$ such that $\mathbf c$
		is a cyclic vector for $\mathbf D-\mathbf B$ in each of the following cases:
		\begin{enumerate}
			\item $m=2$ and $\mathbf D\mathbf c\in\F_2\mathbf c$.
			
			\item $m=3$ and $\mathbf D\mathbf c\notin\F_2\mathbf c$.
			
			\item $m=3$, $\mathbf D\mathbf c\in\F_2\mathbf c$ and there exists
			$\mathbf w\in\F_2^3\setminus\F_2\mathbf c$ such that
			$
			\mathbf D\mathbf w\in\operatorname{span}\{\mathbf c,\mathbf w\}.
			$
		\end{enumerate}
	\end{lemma}
	
	\begin{proof}
		In case~(1), choose any $\mathbf B\in\mathcal O_f$.
		If $\mathbf B\mathbf c=a\mathbf c$ for some $a\in\F_2$, then
		\[
		f(a)=\det(a\mathbf I-\mathbf B)=0,
		\]
		contrary to the irreducibility of $f$.
		Thus $\mathbf B\mathbf c\notin\F_2\mathbf c$.
		Since $\mathbf D\mathbf c\in\F_2\mathbf c$, it follows that
		$(\mathbf D-\mathbf B)\mathbf c\notin\F_2\mathbf c$.
		Hence $\mathbf c,(\mathbf D-\mathbf B)\mathbf c$ form a basis of
		$\F_2^2$, as required.
		
Assume that $m=3$. We first construct a matrix $\mathbf R$ for which
$\mathbf c$ is cyclic for both $\mathbf R$ and $\mathbf D-\mathbf R$.

In case~(2), $\mathbf c$ and $\mathbf D\mathbf c$ are linearly
independent. Choose
$\mathbf v\notin\operatorname{span}\{\mathbf c,\mathbf D\mathbf c\}$
and set $\mathbf w=\mathbf D\mathbf c-\mathbf v$.
Since $\mathbf D\mathbf c=\mathbf v+\mathbf w$, the vectors
$\mathbf c,\mathbf v,\mathbf w$  form a basis of $\F_2^3$.
Define $\mathbf R$ on this basis by
$
\mathbf R\mathbf c=\mathbf v,$$
\mathbf R\mathbf v=\mathbf w$ and $
\mathbf R\mathbf w=\mathbf D\mathbf w-\mathbf v.
$
Then
$
	(\mathbf c,\mathbf R\mathbf c,\mathbf R^2\mathbf c)
	=(\mathbf c,\mathbf v,\mathbf w)$ and $
	\bigl(\mathbf c,(\mathbf D-\mathbf R)\mathbf c,
	(\mathbf D-\mathbf R)^2\mathbf c\bigr)
	=(\mathbf c,\mathbf w,\mathbf v).
$
Thus  $\mathbf c$ is cyclic for $\mathbf R$ and $\mathbf D-\mathbf R$.

In case~(3), let 
$\mathbf v\notin\operatorname{span}\{\mathbf c,\mathbf w\}$.
Define $\mathbf R$ on the basis $\mathbf c,\mathbf w,\mathbf v$ by
$
\mathbf R\mathbf c=\mathbf w,$ $
\mathbf R\mathbf w=\mathbf v$ and $
\mathbf R\mathbf v=\mathbf0.
$
Since $\mathbf R\mathbf c=\mathbf w$ and
$\mathbf R^2\mathbf c=\mathbf v$, the vector $\mathbf c$ is cyclic
for $\mathbf R$. To verify cyclicity for $\mathbf D-\mathbf R$,
write $\mathbf D\mathbf c=d\mathbf c$ with $d\in\F_2$. Then
$
(\mathbf D-\mathbf R)\mathbf c=d\mathbf c-\mathbf w.
$
 Moreover,
\[
(\mathbf D-\mathbf R)^2\mathbf c-\mathbf v
=d(d\mathbf c-\mathbf w)-\mathbf D\mathbf w
\in\operatorname{span}\{\mathbf c,\mathbf w\}.
\]
 Hence $\mathbf c$ is cyclic
for $\mathbf D-\mathbf R$.

In both cases, $\mathbf c$ is cyclic for $\mathbf R$ and 
$\mathbf D-\mathbf R$. Since $\mathbf c$ is cyclic for $\mathbf R$
and $f$ is monic of degree three, Lemma~\ref{lem:class-fiber}(1)
gives a row $\mathbf u\in\F_2^{1\times3}$ such that
$
\mathbf B=\mathbf R+\mathbf c\mathbf u$ and $ \det(x\mathbf I-\mathbf B)=f(x).
$
Thus $\mathbf B\in\mathcal O_f$.
It remains to show that $\mathbf c$ is cyclic for $\mathbf D-\mathbf B$.
It is clear that 
$(\mathbf D-\mathbf B)\mathbf c
=(\mathbf D-\mathbf R)\mathbf c-(\mathbf u\mathbf c)\mathbf c$.
Hence $\mathbf c$ and $(\mathbf D-\mathbf B)\mathbf c$ span
the same subspace as $\mathbf c$ and $(\mathbf D-\mathbf R)\mathbf c$.
Furthermore, 
\[
(\mathbf D-\mathbf B)^2\mathbf c
=(\mathbf D-\mathbf R)^2\mathbf c
-(\mathbf u\mathbf c)(\mathbf D-\mathbf R)\mathbf c
-\bigl(\mathbf u(\mathbf D-\mathbf B)\mathbf c\bigr)\mathbf c.
\]
Since $\mathbf c$ is cyclic for $\mathbf D-\mathbf R$, the vector
$(\mathbf D-\mathbf R)^2\mathbf c$ lies outside
$\operatorname{span}\{\mathbf c,(\mathbf D-\mathbf R)\mathbf c\}$.
The last two terms belong to this span, so
$(\mathbf D-\mathbf B)^2\mathbf c$ also lies outside it.
Therefore $\mathbf c$, $(\mathbf D-\mathbf B)\mathbf c$ and
$(\mathbf D-\mathbf B)^2\mathbf c$ form a basis of $\F_2^3$,
as required.

	\end{proof}
	
	\begin{lemma}\label{lem:scalar-existence}
		Let $q$ be a prime power and let $n,k$ be positive integers
		satisfying~\eqref{eq:threshold}. For every $a\in\F_q^\times$,
		there exist $u,v\in\F_{q^n}^\times$ such that
		$
		u^k+v^k=a.
		$
		Consequently, $N_k(a\mathbf I_n)>0$.
	\end{lemma}
	
	\begin{proof}
		Since $d_n=\gcd(k,q^n-1)$, we have
		$
		(\F_{q^n}^\times)^k
		=(\F_{q^n}^\times)^{d_n}.
		$
		Moreover, since $d_n\le k$ and the right-hand side
		of~\eqref{eq:threshold} is increasing in $k$,
		condition~\eqref{eq:threshold} remains valid
		with $k$ replaced by $d_n$.
		Suppose that there are no $u,v\in\F_{q^n}^\times$
		such that $u^k+v^k=a$.
		By~\eqref{eq:scalar-bound},
		$
		q^n\le 3d_n-1
		+\frac{(d_n-1)(d_n-2)}{2}
		\left\lfloor 2q^{\frac{n}{2}}\right\rfloor.
		$
		Since
		$
		\frac{1}{4}
		\left\lfloor 2q^{\frac{n}{2}}\right\rfloor^2
		\le q^n,
		$
		we obtain
		\[
		\begin{aligned}
			\left(
			\left\lfloor 2q^{\frac{n}{2}}\right\rfloor
			-(d_n-1)(d_n-2)
			\right)^2\le (d_n-1)^2(d_n-2)^2+12d_n-4.
		\end{aligned}
		\]
		Consequently,
		\[
		\begin{aligned}
			\left\lfloor 2q^{\frac{n}{2}}\right\rfloor
			\le (d_n-1)(d_n-2)+
			\left\lfloor
			\sqrt{(d_n-1)^2(d_n-2)^2+12d_n-4}
			\right\rfloor.
		\end{aligned}
		\]
		It follows that
		\begin{equation}\label{eq:scalar-obstruction}
			\begin{aligned}
				q^n
				\le 3d_n-1+\frac{(d_n-1)(d_n-2)}{2}
				\cdot\left(
				(d_n-1)(d_n-2)
				+\left\lfloor
				\sqrt{(d_n-1)^2(d_n-2)^2+12d_n-4}
				\right\rfloor
				\right).
			\end{aligned}
		\end{equation}
		For $d_n=1,2,3$, the right-hand side
		of~\eqref{eq:scalar-obstruction} is $2$, $5$
		and $16$, respectively, contradicting
		\eqref{eq:threshold}.
		For $d_n\ge9$, we have
		\[
		\begin{aligned}
			\bigl((d_n-1)(d_n-2)+1\bigr)^2
			-\bigl((d_n-1)^2(d_n-2)^2+12d_n-4\bigr)
			=2d_n(d_n-9)+9>0.
		\end{aligned}
		\]
		Hence
		\[
		\left\lfloor
		\sqrt{(d_n-1)^2(d_n-2)^2+12d_n-4}
		\right\rfloor
		=(d_n-1)(d_n-2).
		\]
		By~\eqref{eq:scalar-obstruction},
		$
		q^n\le (d_n-1)^2(d_n-2)^2+3d_n-1,
		$
		again contradicting~\eqref{eq:threshold}.
		
		It remains to consider $4\le d_n\le8$.
		Since $q^n$ is a prime power and
		$q^n\equiv1\pmod{d_n}$,
		the pairs satisfying both~\eqref{eq:threshold}
		with $k$ replaced by $d_n$
		and~\eqref{eq:scalar-obstruction} are precisely
		$
		(d_n,q^n)
		=(4,49), (4,53), (6,421), (8,1801).
		$
		For $(d_n,q^n)=(8,1801)$, we have
		\[
		\begin{aligned}
			q^n+1-3d_n
			-\frac{(d_n-1)(d_n-2)}{2}
			\left\lfloor 2q^{\frac{n}{2}}\right\rfloor
			=1801+1-24-21\cdot84
			=14>0,
		\end{aligned}
		\]
		contradicting~\eqref{eq:scalar-bound}
		and the assumption that no nonzero solution exists.
		For each of the remaining three pairs, we have
		\[
		q^n-(d_n-1)(d_n-2)q^{\frac{n}{2}}
		-(d_n-1)>0.
		\]
		Thus, by Lemma \ref{lem:scalar-affine},
		the equation $u^{d_n}+v^{d_n}=a$
		has a solution over $\F_{q^n}$ .
		Since
		$(\F_{q^n}^\times)^{d_n}=(\F_{q^n}^\times)^k$,
		our assumption implies that every solution $(u,v)$
		of $u^{d_n}+v^{d_n}=a$ satisfies $uv=0$.
		Consequently, $a\in(\F_{q^n}^\times)^{d_n}$.
		For $(d_n,q^n)=(4,49),(4,53),(6,421)$,
		respectively, we have
		\[
		\begin{aligned}
			3^4+3^4&=1 \quad\text{in }\F_{49},\\
			4^4+15^4&=1 \quad\text{in }\F_{53},\\
			7^6+28^6&=1 \quad\text{in }\F_{421}.
		\end{aligned}
		\]
		Multiplying the corresponding identity by $a$ gives
		$
		a\in(\F_{q^n}^\times)^{d_n}
		+(\F_{q^n}^\times)^{d_n}
		=(\F_{q^n}^\times)^k+(\F_{q^n}^\times)^k,
		$
		a contradiction.
		Therefore, there exist $u,v\in\F_{q^n}^\times$
		such that $u^k+v^k=a$.
		By~\eqref{eq:multiplication-matrices},
		\[
		\mathbf M_u^k+\mathbf M_v^k
		=\mathbf M_{u^k+v^k}=a\mathbf I_n,
		\qquad \mathbf M_u,\mathbf M_v\in\GL_n(\F_q).
		\]
	\end{proof}
	
	For the next two lemmas, let $n\ge2$ and let
	$\mathbf A\in\operatorname{M}_n(\F_q)$ be nonscalar.
Suppose that $q>2$ or $n=2$ or $n\ge5$.
To prove that $N_k(\mathbf A)>0$, it suffices to find
$\alpha,\beta,\lambda$ satisfying
	\begin{equation}\label{eq:power-class-choice}
		\begin{gathered}
			\alpha\in(\F_{q^n}^\times)^k,\qquad
			[\F_q(\alpha):\F_q]=n,\\
			\beta\in(\F_{q^{n-1}}^\times)^k,\qquad
			[\F_q(\beta):\F_q]=n-1,\\
			\lambda\in (\F_{q}^\times)^k,\qquad \beta\ne\lambda,\qquad
			\Tr_{\F_{q^n}/\F_q}(\alpha)
			+\Tr_{\F_{q^{n-1}}/\F_q}(\beta)+\lambda=\tr\mathbf A.
		\end{gathered}
	\end{equation}
	Let $f,g\in\F_q[x]$ be the monic minimal polynomials of $\alpha$
	and $\beta$ over $\F_q$, respectively. They are irreducible of
	degrees $n$ and $n-1$. If $n=2$, then $g(x)=x-\beta$, so
	$g(\lambda)\ne0$ by the choice of $\beta\ne\lambda$.
	If $n\ge3$, then $\beta\notin\F_q$ and $g$ has no root in $\F_q$,
	so both $\beta\ne\lambda$ and $g(\lambda)\ne0$ hold automatically.
	Since $[\F_q(\alpha):\F_q]=n$ and $[\F_q(\beta):\F_q]=n-1$, their field traces are
	$\tau(f)$ and $\tau(g)$, respectively. Thus
	$
	\tr\mathbf A=\tau(f)+\lambda+\tau(g).
	$
	Lemma~\ref{lem:cover} now gives
	$
	\mathbf A=\mathbf B+\mathbf C, $ $
	\mathbf B\in\mathcal O_f$ and $
	\mathbf C\in\mathcal O_{(x-\lambda)g}.
	$
	By \eqref{eq:root-multiplicities}, $\mathbf B$ and $\mathbf C$ have
	$d_n$ and $d_1d_{n-1}$ invertible $k$-th roots, respectively.
	Choosing one root of each gives $\mathbf X,\mathbf Y\in\GL_n(\F_q)$
	such that $\mathbf A=\mathbf X^k+\mathbf Y^k$.
	
	The cases $q=2$ and $n=3,4$, excluded from the preceding covering
	criterion, will be treated directly in
	Lemma~\ref{lem:higher-dimensional-existence}.
	
	\begin{lemma}\label{lem:dimension-two-existence}
		Let $q$ be a prime power, let $k\ge2$ and let
		$\mathbf A\in\operatorname{M}_2(\F_q)$ be nonscalar.
		If~\eqref{eq:threshold} holds with $n=2$, then $N_k(\mathbf A)>0$.
	\end{lemma}
	
	\begin{proof}
		If $k=2$, then~\eqref{eq:threshold} gives  $q>2$.
		Since $n=2$, You's theorem~\cite[Theorem~1]{you} gives $N_2(\mathbf A)>0$.
		We may therefore assume $k\ge3$. Recall that
		$d_1=\gcd(k,q-1)$, $d_2=\gcd(k,q^2-1)$ and $e=\gcd(d_2,q+1)$.
		For $n=2$, condition~\eqref{eq:threshold} implies
		\begin{equation}\label{eq:quadratic-hypothesis}
			q>(k-1)(k-2).
		\end{equation}		
		If $\#(\F_q^\times)^k\ge3$, then we can choose
		\begin{equation}\label{eq:two-scalar-choice}
			\lambda=1,\qquad
			\beta\in(\F_q^\times)^k\setminus\{1,\tr\mathbf A-1\},\qquad
			t=\tr\mathbf A-1-\beta\ne0.
		\end{equation}
		If $F_2(t)>0$, then \eqref{eq:field-count-definitions} gives
		$\alpha\in(\F_{q^2}^\times)^k\setminus\F_q$ with
		$\Tr_{\F_{q^2}/\F_q}(\alpha)=t$. Thus $\alpha,\beta,\lambda$
		satisfy~\eqref{eq:power-class-choice}.
		Suppose first that $k\ge4$. If $q = 7$ and $k = 4$, then
		$(\F_7^\times)^4=\{1,2,4\}$ and
		$
		\{1,2,4\}+\{1,2,4\}=\F_7^\times,
		\F_7^\times+\F_7^\times=\F_7.
		$
		Thus $\tr\mathbf A$ is a sum of four nonzero fourth powers.
		Since $7\nmid4$, Lemma~\ref{lem:two-dimensional}(1) gives
		$N_4(\mathbf A)>0$. We may now assume $(q,k)\ne(7,4)$.
		If $q=(k-1)^2$, then $k-1\ge3$ is a prime power and
		Lemma~\ref{lem:quadratic-boundary} applies with $q_0=k-1$.
		Assume  that $q\ne(k-1)^2$.
		Since $\F_q^\times$ is cyclic,
		$\#(\F_q^\times)^k=\frac{q-1}{d_1}$.
		For $k\ge5$, it follows that
		\[
		\frac{q-1}{d_1}
		\ge\frac{(k-1)(k-2)}{k}
		=k-3+\frac{2}{k}>k-3\ge2.
		\]
		For $k=4$, \eqref{eq:quadratic-hypothesis} gives $q>6$.
		Since $q=7$ was treated above, we have $q\ge8$.
		If $d_1\le2$, then $\frac{q-1}{d_1}\ge\frac{7}{2}>2$.
		If $d_1=4$, then $q\equiv1\pmod4$ and $q\ne9$, so $q\ge13$
		and $\frac{q-1}{d_1}\ge3$. Thus $\#(\F_q^\times)^k\ge3$. Since at most two values are excluded,
		we can choose $\beta\in(\F_q^\times)^k\setminus\{1,\tr\mathbf A-1\}$
		as in~\eqref{eq:two-scalar-choice}.
		
		If $d_2<k$, then $d_2$ is a proper divisor of $k$, which implies that 
		\[
		d_2\le\frac{k}{2}\le k-2<\sqrt{(k-1)(k-2)}<\sqrt q.
		\]
		Lemma~\ref{lem:field-counts} gives $F_2(t)>0$ for all $t\ne0$.
		We may therefore assume $d_2=k$. In particular,
		$k\mid q^2-1$, $p\nmid k$ and $e=\gcd(k,q+1)$.
		By~\eqref{eq:full-two-refined},
		$
		F_2(t)\ge q-(k-e)\sqrt q-k-e+1
		$ where $t\ne0.	$
		If $e\ge4$ and $(k,e)\ne(4,4)$, then $e\mid k$
		implies $(e-3)(k-3)\ge4$. Since $\sqrt q>k-2$,
		we have
		\[
		\begin{aligned}
			F_2(t)
			&\ge q-(k-e)\sqrt q-k-e+1\\
			&=(\sqrt q-k+2)(\sqrt q+e-2)
			+(e-3)(k-3)-4\\
			&>(e-3)(k-3)-4\ge0.
		\end{aligned}
		\]
		For $k=e=4$, we have $F_2(t)\ge q-7>0$.
		If $e=3$, then $3\mid k$ and $k$ is odd.
		Indeed, if $k$ were even, then $k\mid q^2-1$
		would force $q$ to be odd and $\gcd(k,q+1)$
		to be even. Thus $k\ge9$.
		By~\eqref{eq:quadratic-hypothesis},
		\[
		q\ge(k-1)(k-2)+1
		=\left(k-\frac{3}{2}\right)^2+\frac{3}{4}.
		\]
		Consequently,
		\[
		\begin{aligned}
			F_2(t)
			\ge q-(k-3)\sqrt q-k-2
			=(\sqrt q-k+2)(\sqrt q+1)-4
			>\frac{1}{2}\left(k-\frac{1}{2}\right)-4
			=\frac{2k-17}{4}>0.
		\end{aligned}
		\]
		Suppose $e=2$. Then $k$ is even, $q$ is odd and
		$
		\gcd\left(\frac{k}{2},\frac{q+1}{2}\right)=1,
		$ $
		\frac{k}{2}\mid(q-1)\frac{q+1}{2}.
		$
		Hence $\frac{k}{2}\mid q-1$.
		First suppose $q>(k-1)^2$.
		Since $q-(k-1)^2$ is a positive even integer,
		we have $q-(k-1)^2\ge2$.
		If $q-(k-1)^2=2$, then $q\equiv3\pmod k$.
		Together with $k\mid q^2-1$, this gives $k\mid8$.
		Hence $k\in\{4,8\}$ and
		$
		e=\gcd(k,q+1)=\gcd(k,4)=4,
		$
		a contradiction. Thus $q-(k-1)^2\ge4$ and
		\[
		\begin{aligned}
			F_2(t)
			&\ge q-(k-2)\sqrt q-k-1\\
			&=(\sqrt q-k+1)(\sqrt q+1)-2\\
			&=\frac{(q-(k-1)^2)(\sqrt q+1)}
			{\sqrt q+k-1}-2\\
			&>\frac{q-(k-1)^2}{2}-2\ge0.
		\end{aligned}
		\]			
		Now suppose $q<(k-1)^2$. Since $\frac{k}{2}\mid q-1$, we have
		$
		\frac{k}{2}\mid (k-1)^2-q$ and $
		0<(k-1)^2-q<(k-1)^2-(k-1)(k-2)=k-1.
		$
		Hence
		$
		(k-1)^2-q=\frac{k}{2},$ $
		q=\left(\frac{k}{2}-1\right)(2k-1).
		$
		If $k=4$, then $(q,k)=(7,4)$, which was excluded above.
		If $k\ge6$, both factors exceed one. Since $q$ is a prime power
		and $\frac{k}{2}-1<2k-1$, the smaller factor divides the larger, so
		\[
		\frac{k}{2}-1
		=\gcd\left(\frac{k}{2}-1,2k-1\right)
		=\gcd\left(\frac{k}{2}-1,3\right).
		\]
		Thus $\frac{k}{2}-1=3$, giving $k=8$ and $q=45$,
		contrary to $q$ being a prime power.
		
		Finally, suppose $e=1$. Since $k\mid(q-1)(q+1)$ and
		$\gcd(k,q+1)=1$, we have $k\mid q-1$ and $k$ is odd.
		Thus $q\equiv(k-1)^2\equiv1\pmod k$.
		If $q<(k-1)^2$, this congruence would give
		\[
		q\le(k-1)^2-k=(k-1)(k-2)-1,
		\]
		contrary to~\eqref{eq:quadratic-hypothesis}. Since $q\ne(k-1)^2$,
		we have $q>(k-1)^2$. Hence \eqref{eq:trace-nonzero} yields
		\[
		T_2(t)\ge q-(k-1)\sqrt q>0\qquad(t\ne0).
		\]
		Also $(\F_q^\times)^k\subseteq(\F_{q^2}^\times)^k\cap\F_q^\times$.
		By cyclicity of $\F_{q^2}^\times$, $(\F_{q^2}^\times)^k\cap\F_q^\times$ has order
		\[
		\gcd\left(q-1,\frac{q^2-1}{k}\right)
		=\frac{q-1}{k}\gcd(k,q+1)
		=\frac{q-1}{k}
		=\#(\F_q^\times)^k.
		\]
		The two groups are therefore equal.
		Put $t=\tr\mathbf A-2$. If $t=0$, then
		$\tr\mathbf A=1+1+1+(-1)$ and $-1=(-1)^k$.
		Lemma~\ref{lem:two-dimensional}(1) applies.
		If $t\ne0$, the definition of $T_2(t)$ gives
		$\alpha\in(\F_{q^2}^\times)^k$ with
		$\Tr_{\F_{q^2}/\F_q}(\alpha)=t$.
		If $\alpha\notin\F_q$, apply Lemma~\ref{lem:two-dimensional}(2)
		with $h=1$. If $\alpha\in\F_q$, the intersection identity gives
		$\alpha\in(\F_q^\times)^k$ and
		$
		\tr\mathbf A=1+1+\alpha+\alpha.
		$
		Lemma~\ref{lem:two-dimensional}(1) again applies. This finishes
		the proof for $k\ge4$.
		
		It remains to consider $k=3$. In this case,
		\eqref{eq:threshold} gives  $q>4$.
		Suppose first that $q\ge8$. Since $d_1=\gcd(3,q-1)\le3$, we have
		\[
		\#(\F_q^\times)^3
		=\frac{q-1}{d_1}
		\ge\frac{q-1}{3}>2.
		\]
		We claim that $F_2(t)>0$ for every $t\in\F_q^\times$.
		If $q>9$, then $d_2\le3<\sqrt q$, so the claim follows from
		Lemma~\ref{lem:field-counts}. The same lemma applies when $q=9$,
		since $d_2=\gcd(3,9^2-1)=1$. If $q=8$, then $d_2=e=3$ and
		\eqref{eq:full-two-refined} gives
		$
		F_2(t)\ge 8-3-3+1=3
		$ for $t\in\F_8^\times.
		$
		We may therefore choose $\lambda,\beta,t$ as in
		\eqref{eq:two-scalar-choice}. Since $F_2(t)>0$, there is an element
		$\alpha\in(\F_{q^2}^\times)^3\setminus\F_q$ of trace $t$.
		This gives~\eqref{eq:power-class-choice}.
		
		The remaining prime powers are $q=5$ and $q=7$.
		For $q=5$, both $1$ and $-1$ are cubes. The sums of four elements
		of $\{1,-1\}$ take the values
		$
		-4, -2, 0, 2, 4,
		$
		which represent all elements of $\F_5$. Thus $\tr\mathbf A$ is a sum
		of four nonzero cubes and Lemma~\ref{lem:two-dimensional}(1)
		gives $N_3(\mathbf A)>0$.		
		For $q=7$, we have $d_2=k=3$, $e=\gcd(3,8)=1$ and
		$q>(k-1)^2$. 	Since $d_2=3$,
		\eqref{eq:trace-nonzero} gives $T_2(t)\ge 7-2\sqrt{7}>0$ for $t\in\F_7^\times
		$
		and
		$
		(\F_{49}^\times)^3\cap\F_7^\times=(\F_7^\times)^3.
		$
		Taking $t=\tr\mathbf A-2$ as above and applying
		Lemma~\ref{lem:two-dimensional} gives $N_3(\mathbf A)>0$.
		This completes the proof for $n=2$.

	\end{proof}
	
	\begin{lemma}\label{lem:higher-dimensional-existence}
		Let $q$ be a prime power, let $n\ge3$ and $k\ge2$ be positive integers. Let
		$\mathbf A\in\operatorname{M}_n(\F_q)$ be nonscalar.
		If~\eqref{eq:threshold} holds, then $N_k(\mathbf A)>0$.
	\end{lemma}
	
	\begin{proof}
		By~\eqref{eq:threshold}, we have $q^n>(k-1)^2(k-2)^2$.
		We shall use the inequalities
		\begin{equation}\label{eq:threshold-consequences}
			\begin{aligned}
				q^n&>\max\{k^2,(k-1)^3\} &&(k\ge2),\\
				q^n&>\max\{(k-2)^4,k^{\frac{5}{2}}\} &&(k\ge3),
			\end{aligned}
		\end{equation}
		and
		\begin{equation}\label{eq:large-k-comparison}
			q^n>(k-1)^2(k-2)^2>k^{\frac{10}{3}}
			\qquad(k\ge6).
		\end{equation}
		For $k=2$ and $k=3$, use $q^n>5$ and $q^n>16$, respectively,
		together with $16^2>3^5$.
		For $k\ge4$, the inequalities $(k-1)^2>(k-2)^2>k-1$
		give the comparisons with $(k-2)^4$ and $(k-1)^3$.
		Moreover,
		\[
		\frac{(k-1)^2(k-2)^2}{k^4}
		=\left(1-\frac{1}{k}\right)^2
		\left(1-\frac{2}{k}\right)^2
		\]
		increases with $k$. Multiplying by $k^{\frac{3}{2}}$ or
		$k^{\frac{2}{3}}$ shows that the ratios of $(k-1)^2(k-2)^2$
		to $k^{\frac{5}{2}}$ and $k^{\frac{10}{3}}$ also increase.
		The first comparison holds at $k=4$ since $6^2>4^{\frac{5}{2}}$,
		and the second holds at $k=6$ since $20^3>6^5$.
		Finally, $k^{\frac{5}{2}}>k^2$ for $k\ge2$.
		
		\begin{enumerate}[label=\emph{Case \arabic*.},wide]
			\item \emph{ $n=3$ and $q\ge3$.}
			Let $n=3$. By~\eqref{eq:threshold-consequences},
			$q^3>(k-1)^3$, so $q\ge k$. Assume $q\ge3$.
			If $k<q$, then $d_2,d_3\le k\le q-1$.
			If $k=q$, then $\gcd(q,q^r-1)=1$, so $d_2=d_3=1$.
			Thus $d_2<q$ and $d_3\le q-1$. Lemma~\ref{lem:field-counts}
			gives an element $\beta\in(\F_{q^2}^\times)^k\setminus\F_q$
			and shows that $F_3(t)>0$ for every $t\in\F_q^\times$.
			In particular, if $\lambda\in(\F_q^\times)^k$ and $\beta$ satisfy
			$
			t=\tr\mathbf A-\lambda-\Tr_{\F_{q^2}/\F_q}(\beta)\ne0,
			$
			then we can choose $\alpha\in(\F_{q^3}^\times)^k\setminus\F_q$
			with $\Tr_{\F_{q^3}/\F_q}(\alpha)=t$, as required
			in~\eqref{eq:power-class-choice}.
			
			If $\#(\F_q^\times)^k\ge2$, fix such a $\beta$ and choose
			$
			\lambda\in(\F_q^\times)^k
			\setminus\{\tr\mathbf A-\Tr_{\F_{q^2}/\F_q}(\beta)\}.
			$
			Suppose instead that $(\F_q^\times)^k=\{1\}$. Then $q-1\mid k$.
			Since $k\le q<2(q-1)$, we have $k=q-1$ and take $\lambda=1$.
			By cyclicity of $\F_{q^2}^\times$,
			$
			(\F_{q^2}^\times)^{q-1}
			=\{z\in\F_{q^2}^\times:z^{q+1}=1\}$ and $
			\#(\F_{q^2}^\times)^{q-1}=q+1.
			$
			Among these $q+1$ elements, at most two lie in $\F_q$, since then
			$z^{q+1}=z^2=1$. At most two have trace $\tr\mathbf A-1$, since
			each such element is a root of $x^2-(\tr\mathbf A-1)x+1$.
			If $q\ge4$, then $q+1>4$, so we can choose $\beta$ outside
			$\F_q$ with $\Tr_{\F_{q^2}/\F_q}(\beta)\ne\tr\mathbf A-1$.
			
			It remains to treat $(q,k)=(3,2)$. The kernel of
			$\Tr_{\F_{27}/\F_3}$ has nine elements and contains $\F_3$,
			since $\Tr_{\F_{27}/\F_3}(z)=3z=0$ for $z\in\F_3$.
			The six elements of this kernel outside $\F_3$ form three pairs
			$\{z,-z\}$. Since $\F_{27}^\times$ is cyclic of order $26$,
			$-1$ is a nonsquare. Hence exactly one element of each pair is
			a square and each of these three squares has two square roots.
			By~\eqref{eq:field-count-definitions}, $F_3(0)=6$.
			Together with $F_3(t)>0$ for $t\ne0$, this gives $F_3(t)>0$
			for every $t\in\F_3$. Thus we may take $\lambda=1$, choose any
			$\beta\in(\F_9^\times)^2\setminus\F_3$ and choose $\alpha$ with
			the trace prescribed by~\eqref{eq:power-class-choice}.
			This proves the assertion for $n=3$ and $q\ge3$.
			
			\item 			\emph{ $n=4$ and $q\ge3$.}
			Let $n=4$. For $k\ge3$, \eqref{eq:threshold-consequences} gives
			$q^4>(k-2)^4$, so $q\ge k-1$. For $k=2$, we already have $q\ge k$.
			We show that $F_3(t)>0$ and $F_4(t)>0$ for every $t\in\F_q^\times$.
			If $q\ge k$, then $d_3,d_4\le q-1$ by the same gcd calculation as
			above and Lemma~\ref{lem:field-counts} gives both inequalities.
			It remains to consider $k=q+1$. In this case,
			$
			d_3=\gcd(q+1,q^3-1)=\gcd(q+1,2)\le2\le q-1$ and $
			d_4=\gcd(q+1,q^4-1)=q+1.
			$
			Thus Lemma~\ref{lem:field-counts} still gives $F_3(t)>0$.
			
			To prove $F_4(t)>0$, observe that for $u\in\F_{q^4}$,
			\[
			\begin{aligned}
				\Tr_{\F_{q^4}/\F_q}(u^{q+1})
				=(u+u^{q^2})(u^q+u^{q^3})
				&=\operatorname{N}_{\F_{q^2}/\F_q}
				\bigl(\Tr_{\F_{q^4}/\F_{q^2}}(u)\bigr).
			\end{aligned}
			\]
			The relative trace $\Tr_{\F_{q^4}/\F_{q^2}}$ takes each value in
			$\F_{q^2}$ exactly $q^2$ times. Each $t\in\F_q^\times$ has exactly
			$q+1$ preimages under $\operatorname{N}_{\F_{q^2}/\F_q}$.
			Consequently, $T_4(t)=q^2(q+1)$. Since each nonzero value of
			$u^{q+1}$ has exactly $d_4=q+1$ preimages in $\F_{q^4}^\times$,
			\[
			\#\{\alpha\in(\F_{q^4}^\times)^{q+1}:
			\Tr_{\F_{q^4}/\F_q}(\alpha)=t\}
			=\frac{T_4(t)}{q+1}=q^2.
			\]
			As $\#\F_{q^2}^\times=q^2-1$, at least one such $\alpha$ lies
			outside $\F_{q^2}$. It has degree $4$ over $\F_q$ and hence
			$F_4(t)>0$.
			
			Finally, take $\lambda=1$ and choose
			$b\in\F_q^\times\setminus\{\tr\mathbf A-1\}$. Both $b$ and $\tr\mathbf A-1-b$ are nonzero.
			By the positivity of $F_3(b)$ and $F_4(\tr\mathbf A-1-b)$,
			we can choose $\beta\in(\F_{q^3}^\times)^k$ of degree $3$ and
			$\alpha\in(\F_{q^4}^\times)^k$ of degree $4$ such that
			$
			\Tr_{\F_{q^3}/\F_q}(\beta)=b$ and $
			\Tr_{\F_{q^4}/\F_q}(\alpha)=\tr\mathbf A-1-b.
			$
			These choices satisfy~\eqref{eq:power-class-choice} and prove
			the assertion for $n=4$ and $q\ge3$.
			
			\item 
			\emph{ $q=2$ and $n\in\{3,4\}$.}
			The preceding bounds give $k=2$ in both dimensions. We must show that
			$\mathbf A=\mathbf X^2+\mathbf Y^2$ for some
			$\mathbf X,\mathbf Y\in\GL_n(\F_2)$. 
			We first describe the block construction used in both dimensions.
			Choose $\mathbf v$ such that $\mathbf v,\mathbf A\mathbf v$ are
			linearly independent and take them as the first two basis vectors.
			Put $V_0=\operatorname{span}\{\mathbf v,\mathbf A\mathbf v\}$.
			In this basis,
			\[
			\mathbf A=\begin{pmatrix}0&\mathbf b\\ \mathbf c&\mathbf D\end{pmatrix},
			\qquad
			\mathbf c=(1,0,\ldots,0)^{\top}\in\F_2^{n-1},
			\qquad
			\mathbf A^2\mathbf v=
			\begin{pmatrix}\mathbf b\mathbf c\\ \mathbf D\mathbf c\end{pmatrix}.
			\]
			Since $V_0$ is spanned by the first two basis vectors, we have
			$
			\mathbf D\mathbf c\in\F_2\mathbf c
			$ if and only if $
			\mathbf A^2\mathbf v\in V_0.
			$
			Take $\lambda=1$ and choose $g$ and $f$ from the following table.
			\[
			\begin{array}{c|c|cc}
				n & g(x) & f(x)\ \text{if }\tr\mathbf A=0
				& f(x)\ \text{if }\tr\mathbf A=1\\ \hline
				3 & x^2+x+1 & x^3+x+1 & x^3+x^2+1\\
				4 & x^3+x^2+1 & x^4+x+1 & x^4+x^3+1
			\end{array}
			\]
			These polynomials have no root in $\F_2$. The two quartics have
			remainders $1$ and $x$, respectively, modulo $x^2+x+1$, the only
			monic irreducible quadratic over $\F_2$. Thus all the polynomials
			in the table are irreducible. In each row, $g(1)\ne0$ and
			$\tau(g)=1$, so our choice of $f$ gives
			\[
			\tau(f)+1+\tau(g)=\tau(f)=\tr\mathbf A.
			\]
			
			Whenever $(\mathbf D,\mathbf c)$ satisfies one of the conditions of
			Lemma~\ref{lem:binary}, that lemma gives $\mathbf B\in\mathcal O_g$
			such that $\mathbf c$ is cyclic for $\mathbf D-\mathbf B$.
			Lemma~\ref{lem:class-fiber} then gives a row $\mathbf r$ such that
			$
			\mathbf C=
			\begin{pmatrix}1&\mathbf r\\ \mathbf0&\mathbf B\end{pmatrix}
			\in\mathcal O_{(x-1)g}$ and $
			\mathbf A-\mathbf C\in\mathcal O_f.
			$
			The roots of $f$ and $g$ are nonzero squares in their respective
			finite fields, since squaring is bijective on every finite field of characteristic two.
			By~\eqref{eq:root-multiplicities}, both $\mathbf C$ and
			$\mathbf A-\mathbf C$ have invertible square roots. Taking $\mathbf X^2=\mathbf A-\mathbf C$ and $\mathbf Y^2=\mathbf C$
			gives the required representation.
			
			\begin{enumerate}[
				label=\emph{Case \arabic{enumi}.\arabic*.},
				wide
				]
				\item 	\emph{ $n=3$.}
				If the characteristic polynomial of $\mathbf A$ is irreducible, then
				$\F_2[\mathbf A]\simeq\F_8$. The element $\mathbf A+\mathbf I$ is
				nonzero in this field and $(\mathbf A+\mathbf I)^8=\mathbf A+\mathbf I$.
				Hence
				$
				\mathbf A=\mathbf I^2+\bigl((\mathbf A+\mathbf I)^4\bigr)^2,
				$
				with both roots invertible.
				If the characteristic polynomial is reducible, write it as
				$(x-\varepsilon)(x^2+sx+t)$ with $\varepsilon,s,t\in\F_2$.
				Since $\mathbf A$ is nonscalar, choose $\mathbf u$ such that
				$\mathbf u,\mathbf A\mathbf u$ are linearly independent.
				If $\mathbf A^2\mathbf u\in
				\operatorname{span}\{\mathbf u,\mathbf A\mathbf u\}$, take
				$\mathbf v=\mathbf u$. Otherwise $\mathbf u,\mathbf A\mathbf u,
				\mathbf A^2\mathbf u$ form a basis. In this case take
				$
				\mathbf v=(\mathbf A-\varepsilon\mathbf I)\mathbf u$ and $
				\mathbf A\mathbf v=\mathbf A^2\mathbf u-\varepsilon\mathbf A\mathbf u.
				$
				These two vectors are linearly independent. By Cayley-Hamilton Theorem,
				\[
				(\mathbf A^2+s\mathbf A+t\mathbf I)\mathbf v
				=(\mathbf A^2+s\mathbf A+t\mathbf I)
				(\mathbf A-\varepsilon\mathbf I)\mathbf u=\mathbf0.
				\]
				Hence $\mathbf A^2\mathbf v=s\mathbf A\mathbf v+t\mathbf v\in V_0$.
				Thus in either case $\mathbf D\mathbf c\in\F_2\mathbf c$,
				and Lemma~\ref{lem:binary}(1) gives the block construction above.
				
				\item 
				\emph{$n=4$.}
				If the minimal polynomial of $\mathbf A$ has degree at least three,
				take $\mathbf v$ to be a cyclic generator of the companion block
				corresponding to the minimal polynomial in the rational canonical
				form of $\mathbf A$. Then $\mathbf v,\mathbf A\mathbf v,
				\mathbf A^2\mathbf v$ are linearly independent. Hence
				$\mathbf D\mathbf c\notin\F_2\mathbf c$ and
				Lemma~\ref{lem:binary}(2) applies.	
				Since $\mathbf A$ is nonscalar, the remaining minimal polynomials
				have degree two. Suppose first that the minimal polynomial splits
				over $\F_2$. Choose any $\mathbf v$ for which $\mathbf v$ and
				$\mathbf A\mathbf v$ are linearly independent. The quadratic
				relation gives $\mathbf A^2\mathbf v\in V_0$, so $V_0$ is
				$\mathbf A$-invariant and $\mathbf D\mathbf c\in\F_2\mathbf c$.
				The induced map on $\F_2^4/V_0$ is annihilated by the same product
				of two linear factors, so it has an eigenvector over $\F_2$.
				Choose a representative $\mathbf z\notin V_0$ of this eigenvector.
				Then
			$
				\mathbf A\mathbf z\in V_0+\F_2\mathbf z.
			$
				Take $\mathbf z$ as the third basis vector. In the lower
				three coordinates, $\mathbf c=(1,0,0)^{\top}$ and
				$\mathbf w=(0,1,0)^{\top}$ are the coordinate columns of
				$\mathbf A\mathbf v$ and $\mathbf z$, respectively. The displayed
				inclusion gives
				$\mathbf D\mathbf w\in\operatorname{span}\{\mathbf c,\mathbf w\}$,
				as required by Lemma~\ref{lem:binary}(3).
				
				Finally, if the minimal polynomial is the irreducible quadratic
				$x^2+x+1$, then $\mathbf A^2+\mathbf A+\mathbf I=\mathbf0$.
				In particular, $\mathbf A(\mathbf A+\mathbf I)=\mathbf I$, so
				$\mathbf A$ is invertible and
				$
				\mathbf A=\mathbf I^2+\mathbf A^2.
				$
				This completes the proof for $q=2$ in dimensions three and four.
			\end{enumerate}

			\item 
			\emph{ $n=5$.}
			Let $n=5$. For $k\ge3$, \eqref{eq:threshold-consequences} gives
			$q^5>k^{\frac{5}{2}}$, so $q^2>k$. This also holds for $k=2$.
			Thus $d_4\le k<q^2$ and Lemma~\ref{lem:field-counts} gives
			$\beta\in(\F_{q^4}^\times)^k$ with $[\F_q(\beta):\F_q]=4$.			
			We claim that $d_5<q^{\frac{3}{2}}$. For $k\ge6$,
			\eqref{eq:large-k-comparison} gives $q^5>k^{\frac{10}{3}}$,
			so $d_5\le k<q^{\frac{3}{2}}$. For $2\le k\le5$ and $q\ge3$,
			we have $d_5\le5<3^{\frac{3}{2}}\le q^{\frac{3}{2}}$.
			For $2\le k\le5$ and $q=2$, we have $d_5=\gcd(k,31)=1$.
			Lemma~\ref{lem:field-counts} therefore gives $F_5(t)>0$ for every
			$t\in\F_q$. Taking $\lambda=1$, we can choose
			$\alpha\in(\F_{q^5}^\times)^k$ of degree $5$ over $\F_q$ with
			\[
			\Tr_{\F_{q^5}/\F_q}(\alpha)
			=\tr\mathbf A-1-\Tr_{\F_{q^4}/\F_q}(\beta).
			\]
			This gives~\eqref{eq:power-class-choice} for $n=5$.
			
			\item 
			\emph{ $n\ge6$.}
			We first show that $k\le q^{\frac{n-2}{2}}$.
			This follows from $n\ge6$ when $k\le q^2$.
			If $k>q^2$, then $k-3\ge q^2-2\ge q$ and
			\eqref{eq:threshold} gives
			\[
			q^{\frac{n}{2}}>(k-1)(k-2)=k(k-3)+2>qk.
			\]
			This proves the claim. For $r\in\{n-1,n\}$, we now have
			$
			d_r\le k\le q^{\frac{n-2}{2}}<q^{\frac{r}{2}}.
			$
			Thus Lemma~\ref{lem:field-counts} gives a $k$-th power of degree $r$
			in each extension. Moreover, \eqref{eq:full-all} gives
			\[
			F_r(t)>q^{\frac{r}{2}}
			\bigl(q^{\frac{r-2}{2}}-2d_r\bigr)
			\qquad(t\in\F_q).
			\]
			In particular, if $2d_r\le q^{\frac{r-2}{2}}$, then we can
			prescribe any trace in degree $r$.
			
			Take $\lambda=1$. If $d_n<k$, then $d_n$ is a proper divisor of $k$,
			so $2d_n\le k\le q^{\frac{n-2}{2}}$. Hence $F_n(t)>0$ for all
			$t\in\F_q$. Choose a $k$-th power $\beta$ of degree $n-1$ first,
			and then choose a $k$-th power $\alpha$ of degree $n$ with
			\[
			\Tr_{\F_{q^n}/\F_q}(\alpha)
			=\tr\mathbf A-1-\Tr_{\F_{q^{n-1}}/\F_q}(\beta).
			\]
			If $d_n=k$, then $k\mid q^n-1$ and consequently
			\[
			d_{n-1}=\gcd(k,q^{n-1}-1)
			\mid \gcd(q^n-1,q^{n-1}-1)=q-1.
			\]
			Since $4(q-1)\le q^2$, we have $4(q-1)^2<q^3$. Thus
			$
			2d_{n-1}\le2(q-1)<q^{\frac{3}{2}}
			\le q^{\frac{n-3}{2}}
			$
			and $F_{n-1}(t)>0$ for all $t\in\F_q$. Choose a $k$-th
			power $\alpha$ of degree $n$ first and then choose a $k$-th power
			$\beta$ of degree $n-1$ with
			\[
			\Tr_{\F_{q^{n-1}}/\F_q}(\beta)
			=\tr\mathbf A-1-\Tr_{\F_{q^n}/\F_q}(\alpha).
			\]
			In both cases \eqref{eq:power-class-choice} holds. Since
			$n\ge5$ in the last two parts, Lemma~\ref{lem:cover} applies
			over every $\F_q$. This completes the proof.
		\end{enumerate}
		\smallskip
		
	\end{proof}
	
	\begin{proof}[Proof of Theorem~\ref{thm:existence}]
		Let $\mathbf A\in\operatorname{M}_n(\F_q)$ be nonzero.
		If $\mathbf A=a\mathbf I_n$ with $a\in\F_q^\times$,
		Lemma~\ref{lem:scalar-existence} gives $N_k(\mathbf A)>0$.
		We may therefore assume that $\mathbf A$ is nonscalar.
		If $k=1$, Lemma~\ref{lem:zelinsky} applies.
		For $k\ge2$, the result follows from
		Lemma~\ref{lem:dimension-two-existence} when $n=2$
		and Lemma~\ref{lem:higher-dimensional-existence} when $n\ge3$.
	\end{proof}
	
	\section{Proof of Theorem~\ref{thm:counting}}\label{sec:counting}
	
	For $n\ge2$, call a nonzero vector \emph{normalized} if its first
	nonzero coordinate is $1$. Let
	\[
	V(\mathbf A)=\{\mathbf v\in\F_q^n:
	\mathbf v\text{ is normalized}, \  
	\operatorname{rank}(\mathbf v,\mathbf A\mathbf v)=2\}.
	\]
	If $\mathbf A$ is nonscalar and $e_a=\dim\ker(\mathbf A-a\mathbf I)$, then
	\begin{equation}\label{eq:normalized-vectors}
		\#V(\mathbf A)
		=\frac{q^n-1-\sum_{a\in\F_q}(q^{e_a}-1)}{q-1}
		\ge q^{n-1}-1.
	\end{equation}
	Indeed, each normalized vector represents exactly $q-1$ nonzero
	scalar multiples. It is clear that  $\sum_a e_a\le n$ and  $e_a\le n-1$.
If $e_a=0$ for all $a\in\F_q$, the inequality is immediate.
Otherwise, choose $a\in\F_q$ with $e_a>0$.
It can be verified that 
$
	\sum_{b\in\F_q}(q^{e_b}-1)
	\le q^{e_a}+q^{\sum_{b\ne a}e_b}-2
	\le q^{e_a}+q^{n-e_a}-2
	\le q^{n-1}+q-2,
$
where the last inequality follows from
\[
q^{n-1}+q-q^{e_a}-q^{n-e_a}
=q(q^{e_a-1}-1)(q^{n-e_a-1}-1)\ge0.
\]
This proves~\eqref{eq:normalized-vectors}.
	
	\begin{lemma}\label{lem:squarefree-class-count}
		Let $q$ be a prime power. Let $n\geq 2$ be a positive integer. Let $\mathbf A\in\operatorname{M}_n(\F_q)$ be nonscalar. Let $f,g\in\F_q[x]$ be monic squarefree
		polynomials of degree $n$ with $\tau(f)+\tau(g)=\tr\mathbf A$.
		Suppose at least one of them has a root in $\F_q$. For $q\ge3$, the number of
		decompositions $\mathbf A=\mathbf B+\mathbf C$ in
		$\mathcal O_f\times\mathcal O_g$ is at least $\#V(\mathbf A)b_{n-1}(q)$,
		where, for $r\ge1$ and $q\ge3$,
		\begin{equation}\label{eq:coset-factor}
			b_r(q)=q^{r(r-1)}
			\left(2\prod_{j=1}^{r-1}(1-q^{-j})-1\right).
		\end{equation}
		For every $q$, the number of decompositions is at least
		$q^{(n-1)^2}(1-\frac{3}{q})$. 
	\end{lemma}
	
	\begin{proof}
		For $q=2$, the second assertion is immediate since
		$q^{(n-1)^2}(1-\frac{3}{q})<0$.
		Henceforth assume that $q\ge3$.
		
		Without loss of generality, assume that $g$ has a root
		$\lambda\in\F_q$. Write $g(x)=(x-\lambda)g_0(x)$.
		Since $g$ is squarefree, we have $g_0(\lambda)\ne0$.		
		Fix $\mathbf v\in V(\mathbf A)$. Since $\mathbf v$ and
		$\mathbf A\mathbf v$ are linearly independent, choose
		a basis of $\F_q^n$ whose first two vectors are
		$\mathbf v$ and $\mathbf A\mathbf v$.
		With respect to this basis, write
	$
		\mathbf A=
		\begin{pmatrix}
			0&\mathbf b\\
			\mathbf c&\mathbf D
		\end{pmatrix},
	$
		where $\mathbf c=(1,0,\ldots,0)^\top\in\F_q^{n-1}$
		and $\mathbf D\in\operatorname{M}_{n-1}(\F_q)$.		
		The number of matrices
		$\mathbf R\in\operatorname{M}_{n-1}(\F_q)$
		for which $\mathbf c$ is cyclic is
	$
		q^{n-1}\prod_{j=1}^{n-2}(q^{n-1}-q^j)
		=q^{(n-1)^2}\prod_{j=1}^{n-2}(1-q^{-j}).
	$
		Indeed, for $1\le j\le n-2$, there are $q^{n-1}-q^j$
		choices for $\mathbf R^j\mathbf c$ outside the subspace
		spanned by
		$\mathbf c,\mathbf R\mathbf c,\ldots,
		\mathbf R^{j-1}\mathbf c$.
		Once the basis
		$\mathbf c,\mathbf R\mathbf c,\ldots,
		\mathbf R^{n-2}\mathbf c$
		is chosen, the matrix $\mathbf R$ is uniquely determined
		by the value of $\mathbf R^{n-1}\mathbf c$, which can
		be any vector in $\F_q^{n-1}$.		
		Since $\mathbf R\mapsto\mathbf D-\mathbf R$ is a bijection
		of $\operatorname{M}_{n-1}(\F_q)$, the number of matrices
		$\mathbf R$ for which $\mathbf c$ is cyclic for
		$\mathbf D-\mathbf R$ is also
		$
		q^{(n-1)^2}\prod_{j=1}^{n-2}(1-q^{-j}).
	$
		Since $\operatorname{M}_{n-1}(\F_q)$ contains
		$q^{(n-1)^2}$ matrices, the number of matrices
		$\mathbf R$ for which $\mathbf c$ is cyclic for both
		$\mathbf R$ and $\mathbf D-\mathbf R$ is at least
		\[
		\begin{aligned}
			2q^{(n-1)^2}\prod_{j=1}^{n-2}(1-q^{-j})
			-q^{(n-1)^2}
			=q^{(n-1)^2}
			\left(2\prod_{j=1}^{n-2}(1-q^{-j})-1\right)
			=q^{n-1}b_{n-1}(q).
		\end{aligned}
		\]
		For any row $\mathbf u\in\F_q^{1\times(n-1)}$,
		induction gives
		$
		\begin{aligned}
			(\mathbf R+\mathbf c\mathbf u)^j\mathbf c
			-\mathbf R^j\mathbf c
		\in\operatorname{span}
			\{\mathbf c,\mathbf R\mathbf c,\ldots,
			\mathbf R^{j-1}\mathbf c\}
		\end{aligned}
	$
		for $1\le j\le n-2$.
		Thus $\mathbf c$ is cyclic for $\mathbf R+\mathbf c\mathbf u$
		if and only if it is cyclic for $\mathbf R$.
		The same argument applies to
		$\mathbf D-\mathbf R-\mathbf c\mathbf u$.		
		Since $\mathbf c=(1,0,\ldots,0)^\top$, adding
		$\mathbf c\mathbf u$ to $\mathbf R$ changes its first
		row arbitrarily without affecting either cyclicity
		condition. For any fixed last $n-2$ rows satisfying
		these conditions, exactly one of the $q^{n-1}$
		possible first rows is zero.
		Consequently, there are at least
	$
		\frac{q^{n-1}b_{n-1}(q)}{q^{n-1}}
		=b_{n-1}(q)
	$
		matrices $\mathbf R$ with zero first row for which
		$\mathbf c$ is cyclic for both $\mathbf R$
		and $\mathbf D-\mathbf R$.
		
		For each such matrix $\mathbf R$,
		Lemma~\ref{lem:class-fiber}(1) gives a unique row
		$\mathbf u\in\F_q^{1\times(n-1)}$ such that
	$
		\mathbf S=\mathbf R+\mathbf c\mathbf u$ and $
		\det(x\mathbf I_{n-1}-\mathbf S)=g_0(x).
	$
		Since $\mathbf R$ and $\mathbf S$ differ only in
		the first row, distinct matrices $\mathbf R$ with
		zero first row give distinct matrices $\mathbf S$.
		Moreover, $\mathbf c$ remains cyclic for
		$\mathbf D-\mathbf S$.
		Since
	$
		\tau(f)+\lambda+\tr\mathbf S
		=\tau(f)+\tau(g)=\tr\mathbf A,
	$
		Lemma~\ref{lem:class-fiber}(2) gives a unique row
		$\mathbf t\in\F_q^{1\times(n-1)}$ such that
	$
		\mathbf C=
		\begin{pmatrix}
			\lambda&\mathbf t\\
			\mathbf0&\mathbf S
		\end{pmatrix}$ and $
		\mathbf A-\mathbf C\in\mathcal O_f.
	$
		Furthermore,
		\[
		\begin{aligned}
			\det(x\mathbf I_n-\mathbf C)
			=(x-\lambda)\det(x\mathbf I_{n-1}-\mathbf S)
			=(x-\lambda)g_0(x)=g(x),
		\end{aligned}
		\]
		so $\mathbf C\in\mathcal O_g$.
		
		Returning to the original basis, we obtain at least
		$b_{n-1}(q)$ distinct decompositions for each fixed
		$\mathbf v\in V(\mathbf A)$.
		Since $g_0(\lambda)\ne0$, we have
	$
		\ker(\mathbf C-\lambda\mathbf I_n)=\F_q\mathbf v.
	$
		Hence $\mathbf v$ is uniquely determined by $\mathbf C$
		as its normalized $\lambda$-eigenvector.
		Distinct vectors in $V(\mathbf A)$ therefore give
		disjoint sets of decompositions. Consequently,
		\[
		\#\{(\mathbf B,\mathbf C)\in\mathcal O_f\times\mathcal O_g:
		\mathbf A=\mathbf B+\mathbf C\}
		\ge\#V(\mathbf A)b_{n-1}(q).
		\]
		
		Finally, since $q\ge3$, we have
	$
		\prod_{j=1}^{n-2}(1-q^{-j})
		\ge1-\sum_{j=1}^{n-2}q^{-j}
		\ge1-\frac{1}{q-1}
		\ge\frac12.
	$
		In particular, $b_{n-1}(q)\ge0$.
		By~\eqref{eq:normalized-vectors}
		and~\eqref{eq:coset-factor},
		\begin{equation}\label{eq:one-triple-factor}
			\begin{aligned}
				\frac{\#V(\mathbf A)b_{n-1}(q)}{q^{(n-1)^2}}
				\ge(1-q^{1-n})
				\left(2\prod_{j=1}^{n-2}(1-q^{-j})-1\right)
				\ge1-2\sum_{j=1}^{n-1}q^{-j}+q^{1-n}
				\ge1-\frac{2}{q-1}
				\ge1-\frac{3}{q}.
			\end{aligned}
		\end{equation}
		This completes the proof.
	\end{proof}
	
\begin{lemma}\label{lem:binary-cosets}
	Let $r\ge4$, $\mathbf0\ne\mathbf c\in\F_2^r$, and
	$\mathbf D\in\operatorname{M}_r(\F_2)$.
	Let $g\in\F_2[x]$ be a monic polynomial of degree $r$.
	Then there are at least
	\begin{equation}\label{eq:binary-factor}
		b_r(2)=3\cdot2^{r-4}(2^{r-1}-2)(2^r-8)
		\prod_{j=3}^{r-2}(2^r-3\cdot2^j)
	\end{equation}
	matrices $\mathbf S\in\operatorname{M}_r(\F_2)$
	with characteristic polynomial $g$ for which
	$\mathbf c$ is cyclic for both $\mathbf S$
	and $\mathbf D-\mathbf S$.
	Here an empty product equals $1$.
	If $\mathbf D=a\mathbf I_r+\mathbf c\mathbf u$
	for some $a\in\F_2$ and
	$\mathbf u\in\F_2^{1\times r}$, then there are at least
	$\frac{1}{4}\,2^{r(r-1)}$ such matrices.
\end{lemma}

\begin{proof}
	Adding $\mathbf c\mathbf u$ to $\mathbf S$ preserves
	both cyclicity conditions. Hence the matrices satisfying
	these conditions are partitioned into sets of the form
$
	\{\mathbf S+\mathbf c\mathbf u:
	\mathbf u\in\F_2^{1\times r}\}.
$
	By Lemma~\ref{lem:class-fiber}(1), each such set contains
	exactly one matrix with any prescribed monic
	characteristic polynomial of degree $r$.
	Thus the number of matrices under consideration is
	independent of $g$, and we may assume that $g$ is
	irreducible. In this case every nonzero vector is cyclic
	for every $\mathbf S\in\mathcal O_g$.	
	If $\mathbf D=a\mathbf I_r+\mathbf c\mathbf u$,
	every $\mathbf S\in\mathcal O_g$ satisfies both
	cyclicity conditions. Indeed, $\mathbf c$ is cyclic
	for $\mathbf S$ and hence for $a\mathbf I_r-\mathbf S$,
	while adding $\mathbf c\mathbf u$ preserves cyclicity.
	Therefore, the number of such matrices is
	\[
	\begin{aligned}
		\#\mathcal O_g
		=\frac{\#\GL_r(\F_2)}{2^r-1}
		=2^{r(r-1)}
		\prod_{j=1}^{r-1}(1-2^{-j})
		\ge \frac{1}{2}\,2^{r(r-1)}
		\left(1-\sum_{j=2}^{r-1}2^{-j}\right)
		\ge \frac{1}{4}\,2^{r(r-1)}.
	\end{aligned}
	\]
	Moreover,
$
	\begin{aligned}
		b_r(2)
		\le 3\cdot2^{r-4}\cdot2^{r-1}\cdot2^r
		\cdot2^{r(r-4)}
		<\frac{1}{4}\,2^{r(r-1)}.
	\end{aligned}
$
	Thus both assertions hold for these matrices.
	
	We may therefore assume that
	$\mathbf D\ne a\mathbf I_r+\mathbf c\mathbf u$
	for all $a\in\F_2$ and
	$\mathbf u\in\F_2^{1\times r}$.
	We construct linear maps $\phi$ on successively larger
	subspaces of $\F_2^r$, requiring that the domain contain
	no nonzero $\phi$-invariant subspace.
	By~\cite[Lemmas~2.4--2.5]{ref5}, when the domain is
	extended from dimension $j-1$ to dimension $j$,
	exactly $2^j$ choices for the image of the new basis
	vector violate this condition.
	Moreover, a map satisfying this condition on a subspace
	of dimension $r-1$ has a unique extension with
	characteristic polynomial $g$.
	Starting with $\mathbf v_0=\mathbf c$, we choose a basis
	$\mathbf v_0,\ldots,\mathbf v_{r-1}$ and prescribe
	\begin{equation}\label{eq:binary-basis-construction}
		\phi(\mathbf v_{j-1})
		=\mathbf D\mathbf v_{j-1}+\mathbf v_j,
		\qquad 1\le j\le r-1,
	\end{equation}
	while maintaining the required condition on the domain.
	Since translation by $\mathbf D\mathbf v_{j-1}$
	is a bijection of $\F_2^r$, the preceding extension
	count also applies to the choices of $\mathbf v_j$.
	The resulting map on
	$\operatorname{span}\{\mathbf v_0,\ldots,\mathbf v_{r-2}\}$
	extends uniquely to a matrix $\mathbf S\in\mathcal O_g$.
	As the characteristic is $2$,
$
	(\mathbf D-\mathbf S)\mathbf v_{j-1}=\mathbf v_j
$ and $
	\mathbf v_j=(\mathbf D-\mathbf S)^j\mathbf c.
$
	Thus $\mathbf c$ is cyclic for $\mathbf D-\mathbf S$,
	and distinct completed bases give distinct matrices
	$\mathbf S$.
	
	We first estimate the number of choices at the last step.
	Let $\phi:R\to\F_2^r$ satisfy the required condition,
	where $\dim R=r-2$, and let
	$H=R\oplus\F_2\mathbf v$.
	Suppose that $\phi(R)\not\subseteq H$.
	A vector $\mathbf y\in\F_2^r$ is called admissible if
	extending $\phi$ to $H$ by assigning
	$\mathbf v\mapsto\mathbf y$ leaves no nonzero invariant
	subspace contained in $H$.
	Put $J=\mathbf D\mathbf v+H$.
	We will show that at least $3\cdot2^{r-4}$
	admissible vectors lie outside $J$.	
	For $a\in\F_2$ and $\mathbf z\in R$, assigning
	$\mathbf v\mapsto a\mathbf v+\phi(\mathbf z)-a\mathbf z$
	makes the nonzero vector $\mathbf v-\mathbf z$
	an eigenvector, since its image is
$
	a\mathbf v+\phi(\mathbf z)-a\mathbf z
	-\phi(\mathbf z)
	=a(\mathbf v-\mathbf z).
$
	Consequently, every vector in
$
	a\mathbf v+
	\{\phi(\mathbf z)-a\mathbf z:\mathbf z\in R\}
$
	is inadmissible.
	
	For each $a\in\F_2$, the map
	$\mathbf z\mapsto\phi(\mathbf z)-a\mathbf z$
	is injective on $R$, since a nonzero vector in its
	kernel would generate a nonzero invariant subspace.
	Put
$
	U=\{\mathbf z\in R:\phi(\mathbf z)\in H\}.
$
	Since $\phi(R)\not\subseteq H$ and $\dim H=r-1$,
	we have $\dim U=r-3$.
	Also, $R\subseteq H$ implies
$\{\phi(\mathbf z)-a\mathbf z:\mathbf z\in R\}
		\not\subseteq H$ and $\{\phi(\mathbf z)-a\mathbf z:\mathbf z\in R\}
		\cap H
		=\{\phi(\mathbf z)-a\mathbf z:\mathbf z\in U\}.
$
	Thus 
	$
	\#\left(
	J\cap\left(
	a\mathbf v+
	\{\phi(\mathbf z)-a\mathbf z:\mathbf z\in R\}
	\right)\right)
	=2^{r-3}$ where $a\in\F_2.
$
	
	The direction subspaces of these two intersections are
	$\phi(U)$ and
	$\{\phi(\mathbf z)-\mathbf z:\mathbf z\in U\}$.
	They are distinct. Indeed, if they were equal, then
	both $\phi(\mathbf z)$ and
	$\phi(\mathbf z)-\mathbf z$ would belong to $\phi(U)$
	for every $\mathbf z\in U$, giving $U\subseteq\phi(U)$.
	Since $\phi$ is injective and $\dim U=r-3>0$,
	this would imply $\phi(U)=U$, a contradiction.
	Their intersection therefore has dimension at most
	$r-4$ and hence
	\[
	\#\left(
	J\cap\phi(R)\cap
	\left(
	\mathbf v+
	\{\phi(\mathbf z)-\mathbf z:\mathbf z\in R\}
	\right)\right)
	\le2^{r-4}.
	\]
	It follows that $J$ contains at least
	$2\cdot2^{r-3}-2^{r-4}=3\cdot2^{r-4}$
	inadmissible vectors.
	Exactly $2^{r-1}$ vectors in $\F_2^r$ are admissible,
	and $\#J=2^{r-1}$. Therefore,
	\[
	\#\{\text{admissible }\mathbf y\notin J\}
	=\#\{\text{inadmissible }\mathbf y\in J\}
	\ge3\cdot2^{r-4}.
	\]
	
	We now choose $\mathbf v_1,\mathbf v_2$ and retain a
	vector $\mathbf w$ outside
	$\operatorname{span}\{\mathbf c,\mathbf v_1,\mathbf v_2\}$.
	The map defined on
	$\operatorname{span}\{\mathbf c,\mathbf v_1\}$
	by~\eqref{eq:binary-basis-construction} will satisfy
	the required condition.
	If $\mathbf D\mathbf c\notin\F_2\mathbf c$, put
	$\mathbf w=\mathbf D\mathbf c$ and choose
	$\mathbf v_1\notin
	\operatorname{span}\{\mathbf c,\mathbf w\}$.
	There are $2^r-4$ choices, and
	$\phi(\mathbf c)=\mathbf w+\mathbf v_1
	\notin\F_2\mathbf c$.
	To choose $\mathbf v_2$, exclude the eight vectors in
	$\operatorname{span}\{\mathbf c,\mathbf v_1,\mathbf w\}$
	and the four choices for which the extension has a
	nonzero invariant subspace contained in its domain.
	This leaves at least $2^r-12$ choices.
	Hence there are at least $(2^r-4)(2^r-12)$
	pairs $(\mathbf v_1,\mathbf v_2)$, and
	\[
	\begin{aligned}
		(2^r-4)(2^r-12)
		-(2^{r-1}-2)(2^r-8)
	=(2^r-4)(2^{r-1}-8)\ge0.
	\end{aligned}
	\]
	
	If $\mathbf D\mathbf c\in\F_2\mathbf c$, the induced
	map on $\F_2^r/\F_2\mathbf c$ is nonscalar, since
	otherwise $\mathbf D=a\mathbf I_r+\mathbf c\mathbf u$.
	By~\eqref{eq:normalized-vectors}, there are at least
	$2^{r-2}-1$ nonzero vectors in the quotient space
	that are not eigenvectors.
	Each has two representatives in $\F_2^r$, giving at
	least $2^{r-1}-2$ choices of $\mathbf v_1$ such that
$
	\mathbf D\mathbf v_1
	\notin\operatorname{span}\{\mathbf c,\mathbf v_1\}.
$
	Put $\mathbf w=\mathbf D\mathbf v_1$ and choose
	$\mathbf v_2\notin
	\operatorname{span}\{\mathbf c,\mathbf v_1,\mathbf w\}$
	in $2^r-8$ ways.
	The resulting map satisfies
$
		\phi(\mathbf c)
		=\mathbf D\mathbf c+\mathbf v_1
		\in\operatorname{span}\{\mathbf c,\mathbf v_1\}
		\setminus\F_2\mathbf c$ and $
		\phi(\mathbf v_1)
		=\mathbf w+\mathbf v_2
		\notin\operatorname{span}\{\mathbf c,\mathbf v_1\}.
$
	Consequently,
$
	\phi^{-1}\bigl(
	\operatorname{span}\{\mathbf c,\mathbf v_1\}
	\bigr)=\F_2\mathbf c.
$
	Any invariant subspace contained in the domain would
	therefore lie in $\F_2\mathbf c$, which is not invariant.
	Thus there are again at least
	$(2^{r-1}-2)(2^r-8)$ admissible pairs
	$(\mathbf v_1,\mathbf v_2)$.
	
	Starting from these pairs, the remaining choices are
	made by the same procedure.
	For $3\le j\le r-2$, choose $\mathbf v_j$ outside
$
	\operatorname{span}
	\{\mathbf v_0,\ldots,\mathbf v_{j-1},\mathbf w\}
$
	and prescribe
	$\phi(\mathbf v_{j-1})
	=\mathbf D\mathbf v_{j-1}+\mathbf v_j$.
	The excluded subspace has $2^{j+1}$ elements,
	and exactly $2^j$ choices violate the required
	condition on the extended map.
	Hence at least
$
	2^r-2^{j+1}-2^j=2^r-3\cdot2^j
$
	choices remain at each step.
	At the final step, put
	$
	R=\operatorname{span}
	\{\mathbf v_0,\ldots,\mathbf v_{r-3}\}$ and $
	H=\operatorname{span}
	\{\mathbf v_0,\ldots,\mathbf v_{r-2}\}.
$
	Since $r\ge4$, the initial construction gives
	$\mathbf w\in\phi(R)+H$, whereas the subsequent
	choices ensure that $\mathbf w\notin H$.
	Thus $\phi(R)\not\subseteq H$.
	The preceding estimate supplies at least
	$3\cdot2^{r-4}$ admissible choices for
	$\phi(\mathbf v_{r-2})$ outside
	$\mathbf D\mathbf v_{r-2}+H$.
	For each such extension, set
	$
	\mathbf v_{r-1}
	=\mathbf D\mathbf v_{r-2}
	+\phi(\mathbf v_{r-2})\notin H.
$
	Then $\mathbf v_0,\ldots,\mathbf v_{r-1}$ form a basis.	
	Each completed basis gives a distinct matrix
	$\mathbf S\in\mathcal O_g$ satisfying both cyclicity
	conditions, as observed above.
	Multiplying the numbers of choices gives at least
	\[
	(2^{r-1}-2)(2^r-8)
	\prod_{j=3}^{r-2}(2^r-3\cdot2^j)
	\cdot3\cdot2^{r-4}
	=b_r(2)
	\]
	such matrices.
	The initial reduction shows that the same bounds
	hold for every monic polynomial $g$ of degree $r$.
\end{proof} 
	
	For a monic squarefree $f$ with $f(0)\ne0$, let $w(f)$ be the number
	of invertible $k$-th roots of any matrix in $\mathcal O_f$.
	If $f=\prod_i f_i$, where $f_i$ is irreducible of degree $r_i$ and
	$f_i(\alpha_i)=0$, then
	\begin{equation}\label{eq:squarefree-root-weight}
		w(f)=\prod_i\#\{u\in\F_{q^{r_i}}^\times:u^k=\alpha_i\}.
	\end{equation}
	Indeed, a root commutes with the matrix and acts by multiplication
	on each field summand $\F_{q^{r_i}}$. The choices are independent.
	The $i$-th factor is $d_{r_i}$ if $\alpha_i$ is a $k$-th power and
	zero otherwise.
	
	\begin{proof}[Proof of Theorem~\ref{thm:counting}]
		Assume~\eqref{eq:threshold}. Write $s=\tr\mathbf A$.
		
		\begin{enumerate}[label=\emph{Case \arabic*.},wide]
			\item \emph{$\mathbf A$ is scalar.}
			For $\mathbf A=a\mathbf I_n$, $a\ne0$, Lemma~\ref{lem:scalar-existence}
			gives $u,v\in\F_{q^n}^\times$ with $u^k+v^k=a$.
			For each $\xi,\eta\in\F_{q^n}^\times$ with $\xi^k=\eta^k=1$,
			$
			\mathbf M_{\xi u}^k+\mathbf M_{\eta v}^k
			=\mathbf M_{u^k+v^k}=a\mathbf I_n .
			$
			Multiplication matrices distinguish the $d_n^2$ ordered pairs
			$(\xi u,\eta v)$, so $N_k(\mathbf A)\ge d_n^2$.
			
			\item \emph{$\mathbf A$ is nonscalar and $n=2$.}
			By Theorem~\ref{thm:existence}, choose
			$\mathbf X,\mathbf Y\in\GL_2(\F_q)$ with
			$\mathbf A=\mathbf X^k+\mathbf Y^k$.
			For $\xi,\eta\in\F_q^\times$ satisfying $\xi^k=\eta^k=1$,
			$
			(\xi\mathbf X)^k+(\eta\mathbf Y)^k=\mathbf A.
		$
			Since $\mathbf X,\mathbf Y$ are invertible, these $d_1^2$ ordered
			pairs are distinct, so $N_k(\mathbf A)\ge d_1^2$.
			It remains to prove $N_k(\mathbf A)\ge q-1$ when $d_1^2<q-1$.
			Whenever~\eqref{eq:power-class-choice} holds, fix the
			minimal polynomial of $\alpha$ and the two distinct scalar
			powers $\lambda,\beta$.
			For each $\mathbf v\in V(\mathbf A)$, choose a basis
			beginning with $\mathbf v$ and $\mathbf A\mathbf v$.
			Lemma~\ref{lem:class-fiber}(2), with lower block
			$\mathbf S=(\beta)$, gives a unique decomposition whose
			second summand has characteristic polynomial
			$(x-\lambda)(x-\beta)$.
			Its unique normalized $\lambda$-eigenvector is $\mathbf v$,
			so distinct vectors give distinct decompositions.
			By~\eqref{eq:root-multiplicities},
			\[
			N_k(\mathbf A)
			\ge d_1^2d_2\,\#V(\mathbf A)
			\ge q-1.
			\]
			For $q=2$ existence suffices. For $q=3$, only $k=1$ still needs
			consideration. Take $\lambda=1$, $\beta=-1$, since each trace fiber in
			$\F_9$ contains three elements and at most one scalar.
			For $q\ge4$, the inequality $d_1^2<q-1$ implies
			$\#(\F_q^\times)^k=\frac{q-1}{d_1}\ge3$. If $d_2<\sqrt q$,
			Lemma~\ref{lem:field-counts} and~\eqref{eq:two-scalar-choice} give
			\eqref{eq:power-class-choice}. This includes $k=1,2$ in the range
			under consideration. For $k\ge3$, the proof of
			Lemma~\ref{lem:dimension-two-existence} already supplies the classes except
			for the following cases. At $q=(k-1)^2$ and at $(q,k)=(7,3)$,
			$d_1^2\ge q-1$. If $d_2=k$ and $\gcd(k,q+1)=1$, then
			$d_2=d_1<\sqrt q$. At $(q,k)=(5,3)$ all nonzero scalars are cubes,
			and at $(7,4)$ the fourth powers are $1,2,4$ with pair sums
			$\{1,2,4\}+\{1,2,4\}=\F_7^\times$. In either field choose distinct
			scalar powers $a_1,a_2$ so that $s-a_1-a_2$ is a sum of two scalar
			powers. Over $\F_7$ it suffices to choose $a_1+a_2\ne s$, since the sums
			of distinct fourth powers are $3,5,6$. Fix such $a_1,a_2$ and choose scalar powers $b_1,b_2$
			with $a_1+a_2+b_1+b_2=s$.
			For each $\mathbf v\in V(\mathbf A)$, use the basis
			$\mathbf v,\mathbf A\mathbf v-(a_1+b_1)\mathbf v$
			in~\eqref{eq:triangular-split}.
			Since $a_1\ne a_2$, the first summand has $\mathbf v$
			as its unique normalized $a_1$-eigenvector.
			Both summands have invertible $k$-th roots by
			Lemma~\ref{lem:two-dimensional}(1).
			Thus $N_k(\mathbf A)\ge\#V(\mathbf A)\ge q-1$.
			
			\item \emph{$\mathbf A$ is nonscalar and $n\ge3$.}
			Consider ordered pairs $(f,g)$ of monic squarefree
			polynomials of degree $n$ satisfying
			$f(0)g(0)\ne0$ and $\tau(f)+\tau(g)=s$,
			with at least one of $f,g$ having a root in $\F_q$.
			For $q\ge3$, Lemma~\ref{lem:squarefree-class-count}
			gives at least $\#V(\mathbf A)b_{n-1}(q)$
			decompositions for each such pair.
			
			For $q=2$ and $n\ge5$, the same bound follows
			from Lemmas~\ref{lem:binary-cosets}
			and~\ref{lem:class-fiber}(2).
			Indeed, after interchanging the roles of $f,g$ if
			necessary, fix a root $\lambda$ of $g$ and write
			$g=(x-\lambda)g_0$.
			For each $\mathbf v\in V(\mathbf A)$, use the basis
			and block form from the proof of
			Lemma~\ref{lem:squarefree-class-count}.
			Lemma~\ref{lem:binary-cosets} gives at least
			$b_{n-1}(2)$ matrices $\mathbf S$ with characteristic
			polynomial $g_0$ for which $\mathbf c$ is cyclic
			for both $\mathbf S$ and $\mathbf D-\mathbf S$.
			Lemma~\ref{lem:class-fiber}(2) then determines the
			remaining row uniquely.
			Since $g_0(\lambda)\ne0$, the normalized
			$\lambda$-eigenvector recovers $\mathbf v$.
			Thus different vectors give disjoint families,
			and the same lower bound holds.
			
			Each decomposition contributes $w(f)w(g)$ ordered
			pairs of roots.
			Different pairs $(f,g)$ are distinguished by the
			characteristic polynomials of
			$\mathbf X^k,\mathbf Y^k$.
			Consequently, for $q\ge3$, or for $q=2$ and $n\ge5$,
			\begin{equation}\label{eq:all-weighted}
				N_k(\mathbf A)
				\ge \#V(\mathbf A)b_{n-1}(q)
				\sum_{(f,g)}w(f)w(g).
			\end{equation}
			For each fixed $\mathbf v$, the number of matrices
			$\mathbf S$ with a prescribed monic characteristic
			polynomial of degree $n-1$ satisfying both cyclicity
			conditions is independent of that polynomial.
			This follows from Lemma~\ref{lem:class-fiber}(1)
			and the invariance of cyclicity under adding
			$\mathbf c\mathbf u$.
			Hence the factor $\#V(\mathbf A)b_{n-1}(q)$
			may also be replaced by the sum of these exact
			matrix counts over $\mathbf v\in V(\mathbf A)$.
			
			Let $D(s)$ denote the number of triples
			$(f,g,\lambda)$, where $f,g\in\F_q[x]$ are
			monic irreducible polynomials of degrees $n,n-1$,
			respectively, whose roots belong to
			$(\F_{q^n}^{\times})^k$ and
			$(\F_{q^{n-1}}^{\times})^k$, respectively, and
			$
			\lambda\in(\F_q^\times)^k,
		$ $
			\tau(f)+\tau(g)+\lambda=s.
			$
			Since $n\ge3$, the polynomials
			$f$ and $(x-\lambda)g$ recover the triple and its
			ordering: the first is irreducible and the second
			has $\lambda$ as its unique root in $\F_q$.
			Their root weights are $d_n$ and $d_1d_{n-1}$.
			The two orders give disjoint families, so
			\begin{equation}\label{eq:product-count}
				N_k(\mathbf A)
				\ge 2D(s)d_1d_{n-1}d_n
				\,\#V(\mathbf A)b_{n-1}(q).
			\end{equation}
			If $q\ge5$, then $2(1-\frac{2}{q-1})\ge1$.
			By~\eqref{eq:one-triple-factor}, $D(s)\ge q-1$ therefore suffices.
			
			Suppose first that $q\ge5$ and $n=3$.
			The proof of Lemma~\ref{lem:higher-dimensional-existence}
			gives $k\le q$ and $d_2,d_3\le q-1$ when $k\ge2$. Let
		$
			u=\frac{q-1}{d_1}=\#(\F_q^\times)^k,$ $ 
			G=(\F_{q^2}^\times)^k$ and  $
			\#G=\frac{q^2-1}{d_2}>q-1 .
		$
			Every nonzero trace occurs for a cubic $k$-th power of full degree by Lemma~\ref{lem:field-counts}.
			For each irreducible quadratic $g$ whose roots belong to $G$, at most
			one of the $u$ choices of $\lambda$ makes $s-\lambda-\tau(g)=0$.
			The number of such quadratics is $\frac{1}{2}(\#G-\#(G\cap\F_q^\times))$.
			The intersection is a proper subgroup of $G$. Moreover, any $z$ in the
			intersection satisfies $z^2=\operatorname{N}_{\F_{q^2}/\F_q}(z)
			\in(\F_q^\times)^k$. Hence
		$
			\#(G\cap\F_q^\times)\le\min\{\frac{\#G}{2},\,2u\}$ and $
			D(s)\ge\frac{u-1}{2}\max\{\frac{\#G}{2},\,\#G-2u\}.
		$
			If $u\ge2$, then $d_2$ is a multiple of $d_1$ and differs from
			$q-1$ because $\gcd(d_2,q-1)=d_1<q-1$. Thus
			$d_2\le q-1-d_1=d_1(u-1)$ and $(u-1)\#G\ge u(q+1)$. It follows that
			\[
			\begin{aligned}
				u\ge4&:\quad D(s)\ge\frac{(u-1)\#G}{4}
				\ge\frac{u(q+1)}{4}\ge q-1,\\
				u=2,3&:\quad D(s)\ge\frac{(u-1)(\#G-2u)}{2}
				\ge\frac{u(q+3-2u)}{2}\ge q-1.
			\end{aligned}
			\]
			In the second inequality chain, $u=3$ implies $3\mid q-1$ and $q\ge7$.
			If $u=1$, then $k=q-1$. For $q\ge7$ this contradicts
			\eqref{eq:threshold}, since
			$(q-2)(q-3)\ge\frac{20}{49}q^2>q^{\frac{3}{2}}$.
			The remaining case $(q,n,k)=(5,3,4)$ is included in the finite counts below.
			
			Next suppose that $q\ge5$ and $n=4$.
			By the proof of Lemma~\ref{lem:higher-dimensional-existence},
			and by Lemma~\ref{lem:field-counts} when $k=1$,
			we have $F_3(t)>0$ and $F_4(t)>0$ for every $t\in\F_q^\times$.
			Set $\lambda=1$ and choose
			$t\in\F_q^\times\setminus\{s-1\}$. Then $\tau(g)=t$ and
			$\tau(f)=s-1-t$ give $D(s)\ge q-2$. For $q\ge7$,
			\[
			\frac{2(q-2)}{q-1}\left(1-\frac{2}{q-1}\right)
			\ge 2\cdot\frac{5}{6}\cdot\frac{2}{3}>1.
			\]
			Equations~\eqref{eq:product-count} and~\eqref{eq:one-triple-factor}
			give the desired bound.
			If $q=5$, then $d_4\le k\le6$. Every proper subfield of
			$\F_{625}$ is contained in $\F_{25}$, on which the trace to $\F_5$
			from $\F_{625}$ equals $2\Tr_{\F_{25}/\F_5}$. Thus at most five
			proper-subfield values have a prescribed nonzero trace $t$ and
			\[
			F_4(t)\ge125-(d_4-1)5^{\frac{3}{2}}-5d_4
			\ge95-25\sqrt5>24\ge4d_4
			\]
			by~\eqref{eq:trace-nonzero}. Each quartic accounts for exactly
			$4d_4$ inputs. Hence each of the $q-2$ choices supplies at least
			two quartics, giving $D(s)\ge2(q-2)>q-1$.
			
			For $n\ge5$, the following estimate holds for every $q$.
			The proof of Lemma~\ref{lem:higher-dimensional-existence}
			allows the degree-$r$
			power to be chosen freely for one of $r=n-1,n$, and supplies every
			trace in the other extension. This also holds for $k=1$, since the
			field trace is surjective and the same full-degree trace estimates
			apply. Fix $\lambda=1$. Each Frobenius orbit of degree $r$ in the
			power subgroup yields a different triple. Therefore
			\begin{align}
				D(s)\ge \frac{1}{r}\left(\frac{q^r-1}{d_r}
				-\sum_{j=1}^{\lfloor\frac{r}{2}\rfloor}q^j\right) 
				>\frac{1}{r}\left[
				q^{\frac{r}{2}}\left(\frac{q^{\frac{r}{2}}}{k}
				-\frac{q}{q-1}\right)-1\right].
				\label{eq:free-triple-count}
			\end{align}
			Under~\eqref{eq:threshold} we have $k<q^{\frac{n}{4}}+2$.
			For $q\ge5$ this gives $k<\frac{4}{3}q^{\frac{n}{4}}$ and
			\[
			\frac{q^{\frac{r}{2}}}{k}-\frac{q}{q-1}
			>\frac{3}{4}q^{\frac{n-2}{4}}-\frac{5}{4}>1,
			\qquad
			D(s)>\frac{q^{\frac{r}{2}}-1}{r}\ge\frac{q^2-1}{4}\ge q-1.
			\]
			Here $5^{\frac{3}{4}}>3$ and $r\ge4$. The middle inequality follows
			from the increasing averages of the first $r$ terms of
			$1,\sqrt q,q,\ldots$. This proves~\eqref{eq:threshold-count}
			for all $q\ge5$, apart from the indicated finite case.
			
			It remains to consider $q\in\{2,3,4\}$ and the
			exceptional case $(q,n,k)=(5,3,4)$.
			For $q=4$, \eqref{eq:one-triple-factor} gives
			$\#V(\mathbf A)b_{n-1}(4)\ge\frac{1}{3}\,4^{(n-1)^2}$, so $D(s)\ge5$ suffices.
			For $q=3$ and $r\ge2$,
			\[
			\prod_{j=1}^{r-1}(1-3^{-j})\ge\frac{2}{3}
			\left(1-\sum_{j=2}^{r-1}3^{-j}\right)=\frac{5}{9}+3^{-r}.
			\]
			Using this in~\eqref{eq:coset-factor} with~\eqref{eq:normalized-vectors} gives
			\[
			\frac{\#V(\mathbf A)b_{n-1}(3)}{3^{(n-1)^2}}
			\ge(1-3^{1-n})\left(\frac{1}{9}+2\cdot3^{1-n}\right)\ge\frac{1}{9}.
			\]
			Thus $D(s)\ge9$ suffices.
			For $q=2$ and $r\ge4$, \eqref{eq:binary-factor} gives
			\[
			\begin{aligned}
				\frac{2(2^r-1)b_r(2)}{2^{r^2}}
%				&=
%				\frac{3}{16}(1-2^{-r})(1-2^{2-r})(1-2^{3-r})
%				\prod_{j=2}^{r-3}\left(1-\frac{3}{2^j}\right)\\
				\ge\frac{3}{16}
				\prod_{j=2}^{r}\left(1-\frac{3}{2^j}\right)
				\ge\frac{3}{16}\cdot\frac{1}{4}\cdot\frac{5}{8}
				\left(\frac{13}{16}\right)^2
				>\frac{1}{52}.
			\end{aligned}
			\]
			The second inequality uses
			$\prod_{j=5}^r(1-\frac{3}{2^j})
			\ge1-\sum_{j=5}^r\frac{3}{2^j}
			\ge\frac{13}{16}$.
			Combining this estimate, with $r=n-1$,
			with~\eqref{eq:normalized-vectors}
			and~\eqref{eq:product-count} shows that
			$D(s)\ge52$ suffices for $q=2$ and $n\ge5$.
			
			For the following ranges $k<\frac{3}{2}q^{\frac{n}{4}}$ and
			\eqref{eq:free-triple-count} gives
			\[
			\begin{array}{c|c|c}
				(q,n)&\displaystyle
				\frac{q^{\frac{r}{2}}}{k}-\frac{q}{q-1}\text{ exceeds}
				&\text{consequence}\\ \hline
				q=3,4,\ n\ge8&\frac{2}{3}3^{\frac{3}{2}}-\frac{3}{2}>\frac{3}{2}
				&D(s)>\frac{3\cdot3^{\frac{r}{2}}-2}{2r}>9\\[2pt]
				q=2,\ n\ge16&\frac{2}{3}2^{\frac{7}{2}}-2>5
				&D(s)>\frac{5\cdot2^{\frac{r}{2}}-1}{r}>52 .
			\end{array}
			\]
			
			For the remaining dimensions we compute $D(s)$ directly.
			Each degree-$r$ irreducible polynomial whose roots are $k$-th powers
			of trace $t$ accounts for exactly $rd_r$ inputs in $F_r(t)$. Therefore
			\begin{equation}\label{eq:triple-convolution}
				D(s)=\frac{1}{n(n-1)d_nd_{n-1}}
				\sum_{\lambda\in(\F_q^\times)^k}\sum_{t\in\F_q}
				F_n(s-\lambda-t)F_{n-1}(t).
			\end{equation}
			For an explicit computation, the quotient $\frac{F_r(t)}{rd_r}$ is
			the number of degree-$r$ irreducible factors of
			$x^{(q^r-1)/d_r}-1$ with trace $t$.
			The minimum over all $s$ and all $k$ satisfying~\eqref{eq:threshold}
			in each indicated range is as follows.
			\[
			\begin{array}{c|c|c|r}
				q&n&\text{omitted }(n,k)&\min D(s)\\ \hline
				2&7\text{--}15&(7,3)&54\\
				3&3\text{--}7 &(3,2),(4,4)&10\\
				4&3\text{--}7 &(3,3)&28
			\end{array}
			\]
			Each minimum exceeds the corresponding sufficient count above.
			
			For the following exceptions we use~\eqref{eq:all-weighted}.
			Its sum is computed by factoring the monic squarefree polynomials of
			degree $n$ with nonzero constant term. For each irreducible factor $f_i$ of degree $r_i$,
			its contribution to $w(f)$ is $d_{r_i}$ if
			$f_i\mid x^{(q^{r_i}-1)/d_{r_i}}-1$ and zero otherwise. Multiplying over
			the factors and grouping the ordered pairs by $s=\tau(f)+\tau(g)$ gives
			\[
			\begin{array}{c|c|c|c}
				(q,n,k)&d_1d_{n-1}d_n&
				\displaystyle\min_s\frac{\sum_{(f,g)}w(f)w(g)}{d_1d_{n-1}d_n}
				& (q^{n-1}-1)b_{n-1}(q)\\ \hline
				(3,4,4)&16&14&26\cdot135\\
				(4,3,3)&27&8 &15\cdot8\\
				(5,3,4)&64&10&24\cdot15
			\end{array}
			\]
			The products of the last two columns are respectively greater than
			$2\cdot3^9$, $3\cdot4^4$, and $4\cdot5^4$, as required.
			
			For $q=2$ and $n=5,6$, use the exact matrix counts
			in~\eqref{eq:all-weighted}.
			For each $\mathbf v\in V(\mathbf A)$, choose a basis
			beginning with $\mathbf v,\mathbf A\mathbf v$,
			so $\mathbf c=(1,0,\ldots,0)^\top$.
			By Lemma~\ref{lem:class-fiber}(1), each matrix
			$\mathbf R$ with zero first row satisfying both
			cyclicity conditions determines a unique matrix
			$\mathbf S=\mathbf R+\mathbf c\mathbf u$ with any
			prescribed monic characteristic polynomial of
			degree $n-1$.
			Conversely, zeroing the first row of $\mathbf S$
			recovers $\mathbf R$.
			Thus the factor replacing
			$\#V(\mathbf A)b_{n-1}(2)$ is
			\[
			\sum_{\mathbf v\in V(\mathbf A)}
			\#\left\{\mathbf R\in\operatorname{M}_{n-1}(\F_2):
			\begin{array}{l}
				\mathbf R\text{ has zero first row},\\
				\mathbf c\text{ is cyclic for }\mathbf R\text{ and }\mathbf D-\mathbf R
			\end{array}\right\},
			\]
			where $\mathbf D$ is taken in the basis chosen for $\mathbf v$.
			The inner count tests $2^{(n-1)(n-2)}$ matrices by the cyclicity
			criterion. Taking the minimum over the nonscalar rational canonical
			forms gives the third column below. The last column also minimizes
			over all admissible $k$.
			\[
			\begin{array}{c|r|r|r}
				n&\text{nonscalar forms}&\text{minimum total count}
				&\displaystyle\min_{s,k}\frac{\sum_{(f,g)}w(f)w(g)}{d_1d_{n-1}d_n}\\ \hline
				5&72&11\,520&6\\
				6&164&5\,806\,080&20
			\end{array}
			\]
			Indeed $6\cdot11\,520>2^{16}$ and $20\cdot5\,806\,080>2^{25}$.
			For $(q,n,k)=(2,7,3)$ the normalized weight sum is at least $64$.
			If both eigenspaces have dimension at most five, there are at most
			$(2^5-1)+(2^2-1)=34$ nonzero eigenvectors, so $\#V(\mathbf A)\ge127-34=93$.
			Otherwise $\mathbf A-a\mathbf I_7$ has rank one
			for some $a\in\F_2$.
			In the basis chosen for $\mathbf v$, its image is
			spanned by $\mathbf A\mathbf v-a\mathbf v$.
			Hence $\mathbf D=a\mathbf I_6+\mathbf c\mathbf u$
			for some row $\mathbf u$.
			Now $\#V(\mathbf A)\ge63$, and
			Lemma~\ref{lem:binary-cosets} gives at least
			$\frac{1}{4}\,2^{30}$ matrices $\mathbf S$
			with the prescribed characteristic polynomial
			for each $\mathbf v$.
			The two estimates suffice since 
		$
			64\min\left\{
			93b_6(2),\,63\cdot\frac{1}{4}\,2^{30}
			\right\}>2^{36}.
		$
			
			The remaining cases have $q=2$, $n=3,4$, $k=1,2$, or
			$(q,n,k)=(3,3,2)$. Here we tabulate the frequency of each $k$-th power on $\GL_n(\F_q)$.
			For each nonscalar similarity class evaluate
			\[
			N_k(\mathbf A)=\sum_{\mathbf B\in\operatorname{M}_n(\F_q)}
			\#\{\mathbf X\in\GL_n(\F_q):\mathbf X^k=\mathbf B\}
			\#\{\mathbf Y\in\GL_n(\F_q):\mathbf Y^k=\mathbf A-\mathbf B\}.
			\]
			This gives
			\[
			\begin{array}{c|c|r|r}
				(q,n)&k&\min_{\mathbf A\ {\rm nonscalar}}N_k(\mathbf A)
				&(q-1)d_1d_{n-1}d_nq^{(n-1)^2}\\ \hline
				(2,3)&1,2&48,\ 16&16\\
				(2,4)&1,2&5\,824,\ 1\,920&512\\
				(3,3)&2&3\,024&1\,296
			\end{array}
			\]
			For $q=k=2$ and $n=3$ this sum equals $16$ at
			$\mathbf A=\mathbf I_3+\mathbf E_{12}$, where $\mathbf E_{12}$ is the
			matrix unit. Thus equality occurs in the last case of~\eqref{eq:threshold-count}.
		\end{enumerate}
		This completes the proof of~\eqref{eq:threshold-count}.
	\end{proof}

	\section{Conclusion}\label{sec:conclusion}
	
	In this paper, we have established an explicit sufficient
	condition for every nonzero matrix over $\F_q$ to be
	a sum of two $k$-th powers of invertible matrices.
	Our condition improves the previously known bound
	$q^n>(k-1)^4$ for every $k\ge4$ and holds in every
	characteristic.
	
	Under the same condition, we have further obtained
	explicit lower bounds on the number of ordered
	representations for both scalar and nonscalar matrices.
	In particular, for every nonscalar
	$\mathbf A\in\operatorname{M}_n(\F_q)$ with $n\ge3$,
	$
	N_k(\mathbf A)\ge
	(q-1)d_1d_{n-1}d_nq^{(n-1)^2}
	$
	and equality is attained for a nonscalar matrix when
	$q=k=2$ and $n=3$.
	Our approach combines character sum estimates over
	finite fields with additive decompositions by conjugacy
	classes and the enumeration of invertible $k$-th roots.
	
	Further problems include improving the sufficient
	condition for existence, characterizing equality in
	the lower bounds for $N_k(\mathbf A)$, and determining
	how the number of representations depends on the
	similarity class of $\mathbf A$.

\section{Acknowledgements}
AI tools were used solely to check for mathematical gaps and grammatical errors. The authors take full responsibility for the content and accuracy of this paper.

\end{document}